\documentclass[11pt,reqno]{amsart}
\usepackage[T1]{fontenc}
\usepackage{lmodern,amsmath,amssymb,mathtools,microtype}
\usepackage[a4paper,margin=29mm]{geometry}
\usepackage[hidelinks]{hyperref}
\newcommand{\proofstep}[1]{\par\addvspace{5pt}\noindent\textbf{#1}\enspace\ignorespaces}
\makeatletter
\renewcommand{\subsection}{\@startsection{subsection}{2}{\z@}%
  {1.0\baselineskip plus .3\baselineskip minus .2\baselineskip}%
  {.45\baselineskip plus .1\baselineskip}%
  {\normalfont\bfseries}}
\makeatother
\hypersetup{pdftitle={R-linear preservers of nilpotence and quasinilpotence in semisimple Banach algebras},pdfauthor={Zakariae Aznay and Fadil Chabbabi}}
\newtheorem{theorem}{Theorem}[section]
\newtheorem{lemma}[theorem]{Lemma}
\newtheorem{proposition}[theorem]{Proposition}
\newtheorem{corollary}[theorem]{Corollary}
\theoremstyle{remark}
\newtheorem{question}[theorem]{Question}
\newcommand{\C}{\mathbb C}
\newcommand{\R}{\mathbb R}
\newcommand{\cone}{\mathcal S}
\newcommand{\rad}{\operatorname{rad}}
\newcommand{\Q}{\mathcal Q}
\newcommand{\Nil}{\operatorname{Nil}}
\newcommand{\nilrad}{\mathfrak n}
\newcommand{\Nn}{\mathcal N_{n_0}}
\newcommand{\En}{\mathcal N_{n_0}^{\mathrm{ex}}}
\newcommand{\gencone}{\mathcal G}
\newcommand{\hull}{\mathcal H}
\newcommand{\testcone}{\mathcal H_2}
\newcommand{\ad}{\operatorname{ad}}
\newcommand{\Ad}{\operatorname{Ad}}
\newcommand{\ran}{\operatorname{ran}}
\newcommand{\spn}{\operatorname{span}}
\newcommand{\End}{\operatorname{End}}
\newcommand{\B}{\mathcal B}

\title[$\R$-linear preservers of nilpotence and quasinilpotence]{$\R$-linear preservers of nilpotence and quasinilpotence in semisimple Banach algebras}
\author[Z. Aznay]{Zakariae Aznay}
\author[F. Chabbabi]{Fadil Chabbabi}
\makeatletter
\renewcommand{\@setauthors}{%
  \begingroup
  \trivlist\centering\normalfont
  \@topsep30\p@\relax
  \advance\@topsep by -\baselineskip
  \item\relax
  {\large Zakariae Aznay\qquad Fadil Chabbabi\par}
  \vspace{0.5em}
  {\normalsize Laboratory (A.F.N.L.A.), Department of Mathematics, Faculty of Sciences,\par
  Abdelmalek Essa\^adi University, T\'etouan, Morocco\par}
  \vspace{0.4em}
  {\small\texttt{aznayzakariae@gmail.com}\qquad\texttt{f.chabbabi@uae.ac.ma}\par}
  \endtrivlist
  \endgroup
}
\makeatother
\date{}
\begin{document}
\begin{abstract}
We study $\R$-linear surjections between Banach algebras preserving nilpotence, nilpotence of index at most $n$, nilpotence of index exactly $n$, or quasinilpotence in both directions. If the domain is semisimple and either algebra is spanned by the corresponding nilpotents, these maps are central invertible multiples of Jordan isomorphisms. For quasinilpotence preservers, the spanning hypothesis concerns all nilpotents. We also establish kernel formulas in terms of the prime and Jacobson radicals.
\end{abstract}
\maketitle
\section{Introduction}
In \cite{aznaychabbabi}, we studied maps preserving invertibility, the spectrum and the spectral radius on Banach algebras. In particular, we proved that every unital surjective complex-linear map between semisimple Banach algebras preserving the spectral radius is a Jordan isomorphism. This gives an affirmative answer to the spectrum-preserving form of Kaplansky's conjecture. In the present paper, we continue this study by considering $\R$-linear maps preserving nilpotence or quasinilpotence in both directions.

Throughout, all algebras are nonzero, complex and unital. Unless otherwise stated, linearity is over $\C$. We write $\sigma(a)$, $r(a)$ and $\rad(A)$ for the spectrum, spectral radius and Jacobson radical, respectively.
For a Banach algebra $A$ and an integer $n\ge1$, put
\[
\begin{aligned}
 \mathcal N_n(A)&=\{a\in A:a^n=0\}, &\mathcal N_n^{\mathrm{ex}}(A)&=\{a\in A:a^n=0,\ a^{n-1}\ne0\},\\
 \Nil(A)&=\bigcup_{n\ge2}\mathcal N_n(A),&\Q(A)&=\{a\in A:r(a)=0\}.
\end{aligned}
\]
Write $Z(A)$ for the centre and $A^\times$ for the group of invertible elements. A $\R$-linear Jordan isomorphism (respectively, epimorphism) is a $\R$-linear bijection (respectively, surjection) $J$ satisfying $J(a^2)=J(a)^2$ for all $a$ in its domain. Each of the four sets is invariant under multiplication by nonzero complex scalars. Hence its real and complex linear spans coincide. We fix $n_0\ge2$ when an index is prescribed. The index of a nilpotent $a$ is $\min\{m\ge1:a^m=0\}$.

For a complex vector space $V$, $\End(V)$ denotes its algebraic endomorphisms. For a Banach space $X$, $\B(X)$ is the algebra of bounded linear operators, $X^*$ its continuous dual, and $\ran P$ the range of an operator $P$. We write $I_V$ for the identity on $V$ (or $I$ when the space is clear). Closures of subspaces are norm closures.

For $x\in V$ and an algebraic linear functional $f$ on $V$, $x\otimes f$ denotes the map $v\mapsto f(v)x$. On a Banach space $X$ we take $x\in X$ and $f\in X^*$ when considering bounded rank-one operators.

\begin{samepage}
For $k\ge2$, let $W_k$ be the subspace of the algebraic tensor power $V^{\otimes k}$ spanned by the elementary tensors with two equal factors. The exterior power and exterior product are defined by
\[
 \bigwedge^k V=V^{\otimes k}/W_k,\qquad
 u_1\wedge\cdots\wedge u_k=u_1\otimes\cdots\otimes u_k+W_k.
\]
Recall that $u_1\wedge\cdots\wedge u_k=0$ if and only if $u_1,\ldots,u_k$ are linearly dependent.
\par
\end{samepage}

Throughout, $\cone\in\{\Nn,\En,\Nil,\Q\}$, with the same choice for both algebras. The four choices correspond, respectively, to index at most $n_0$, index exactly $n_0$, unrestricted nilpotence, and quasinilpotence. All spans are complex-linear. Put
\[
 \gencone(A)=\cone(A)\cap\Nil(A)=
 \begin{cases}\cone(A),&\cone\ne\Q,\\ \Nil(A),&\cone=\Q.\end{cases}
\]
Our aim is to classify surjective $\R$-linear maps satisfying
\[
 a\in\cone(A)\iff T(a)\in\cone(B).
\]

Let $\nilrad(A)$ denote the prime radical (or lower Baer radical) of $A$. For Banach algebras, the following identity is classical \cite{dixon,grabiner}; see also \cite[p.~421]{somersetwillis}:
\[
 \nilrad(A)=\bigcap_{P\text{ prime}}P
 =\sum_{\substack{I\triangleleft A\\ I\text{ nilpotent}}}I
 \subseteq\rad(A).
\]
Here ideals need not be closed, and the sum is algebraic. Products of ideals are algebraic spans of products; in particular, $I^m=\spn\{x_1\cdots x_m:x_j\in I\}$. Thus $A$ is semiprime if and only if $\nilrad(A)=\{0\}$, whereas $A$ is semisimple if and only if $\rad(A)=\{0\}$. For additive surjections preserving $\cone$ in both directions, we show that
\[
 \begin{aligned}
 T^{-1}(\nilrad(B))&=\nilrad(A) &&(\cone=\Nil),\\
 T^{-1}(\rad(B))&=\rad(A) &&(\cone=\Q).
 \end{aligned}
\]
The second identity follows from Zem\'anek's characterization \cite{zemanek}. If $B$ is semiprime in the first case, or semisimple in the second, the kernel is respectively $\nilrad(A)$ or $\rad(A)$ (Propositions~\ref{nilkernel} and~\ref{inject}). In particular, for unrestricted nilpotence preservers with semiprime range, injectivity is equivalent to semiprimeness of the domain. No spanning hypothesis is needed.

\proofstep{Example 1. Semisimplicity and injectivity.} Let $E=\B(\ell^2)$ and $A=E[\varepsilon]/(\varepsilon^3)$, with central $\varepsilon$ and the sum norm. The algebra $E$ has no tracial states: if $v_1,v_2$ are isometries with orthogonal ranges and $v_1v_1^*+v_2v_2^*=1_E$, a tracial state $\tau$ would satisfy $1=\tau(1_E)=\tau(v_1^*v_1)+\tau(v_2^*v_2)=2$. Hence $E=\spn\mathcal N_2(E)$ by \cite[Lemma 3]{mathieu}. Since
\[
 \mathcal N_2(E)\cup\varepsilon\mathcal N_2(E)\cup\varepsilon^2\mathcal N_2(E)
 \subseteq\mathcal N_2(A),
\]
we have $A=\spn\mathcal N_2(A)$. Moreover,
\[
 \rad(A)=\varepsilon E+\varepsilon^2 E,\qquad (\rad(A))^3=0.
\]
For $x=a+\varepsilon b+\varepsilon^2c$, the quotient map $A\to A/\rad(A)\simeq E$ gives
\[
 \sigma_A(x)=\sigma_E(a),\qquad x\in\Nil(A)\iff a\in\Nil(E).
\]
Indeed, $a^m=0$ implies $x^m\in\rad(A)$ and hence $x^{3m}=0$.
Thus the unital continuous complex-linear bijection
\[
 T(a+\varepsilon b+\varepsilon^2 c)=a+2\varepsilon b+2\varepsilon^2 c
\]
preserves nilpotence in both directions and satisfies $\sigma_A(T(x))=\sigma_A(x)$ for every $x\in A$. In particular, it preserves quasinilpotence in both directions. However,
\[
 T(\varepsilon^2)=2\varepsilon^2\ne4\varepsilon^2=T(\varepsilon)^2.
\]
Thus even the square-zero spanning hypothesis does not suffice without semisimplicity for nilpotence and quasinilpotence preservers. Moreover, the quotient map $A\to E$, $a+\varepsilon b+\varepsilon^2c\mapsto a$, preserves both sets in both directions and is not injective, although $E$ is semisimple.

\proofstep{Example 2. Necessity of spanning.} Indeed, if $A$ is semisimple, $\dim_{\C}A>1$ and $\spn\cone(A)\ne A$, there is a unital complex-linear bijection preserving $\cone(A)$ in both directions which is not Jordan (Proposition~\ref{necessary}). If $\overline{\spn\cone(A)}\ne A$, such a bijection can be chosen continuous.

For quasinilpotence preservers, this leads to the question whether
\[
 A=\spn\Q(A)\quad\text{or}\quad B=\spn\Q(B)
\]
is sufficient. We prove the classification when either algebra is spanned by nilpotents. For the three nilpotence conditions we obtain the natural spanning hypothesis itself:
\[
 A=\spn\gencone(A)\quad\text{or}\quad B=\spn\gencone(B).
\]
We also treat the norm-dense analogue. For the three nilpotence conditions, semisimplicity of the domain suffices for the classification, while semiprimeness suffices for injectivity. For square-zero preservers, semisimplicity of either algebra suffices for the classification. For quasinilpotence, we also obtain a Jordan epimorphism classification when only the range is semisimple. Automatic injectivity for higher fixed indices with semisimple range, and the general quasinilpotent-spanning question, remain open in our investigation.

Section~2 gives the classification, the kernel results and the one-sided semisimplicity extensions. The main technical result is Theorem~\ref{gen}. Sections~\ref{repr}--\ref{real} establish it by passing from square-zero test elements to two local identities and then to a Lie identity. Section~\ref{finalsec} proves the necessity of the spanning condition and states the two open questions.

\section{Main results}
\begin{theorem}\label{main}
Let $A,B$ be semisimple Banach algebras and let $T:A\to B$ be a $\R$-linear surjection. Suppose either
\begin{enumerate}
\item $A=\spn\gencone(A)$ or $B=\spn\gencone(B)$, or
\item $T$ is continuous and one of $A,B$ is densely spanned by its set $\gencone$.
\end{enumerate}
The condition
\[
 a\in\cone(A)\quad\Longleftrightarrow\quad T(a)\in\cone(B)\qquad(a\in A)
\]
holds if and only if
\[
 T(a)=cJ(a)\quad(a\in A),
 \qquad c=T(1_A)\in Z(B)\cap B^\times,
\]
where $J:A\to B$ is a $\R$-linear Jordan isomorphism. Moreover, $T$ is continuous. In particular,
$T(a)^2=T(1_A)T(a^2)$ for all $a\in A$.
\end{theorem}

We refer to the alternative with norm-dense spans and continuity as the dense case.

\begin{proposition}\label{inject}
Let $T:A\to B$ be an additive surjection preserving quasinilpotence in both directions. Then
\[
 T^{-1}(\rad(B))=\rad(A),\qquad T(\rad(A))=\rad(B).
\]
In particular, if $A$ is semisimple, then $T$ is bijective and $B$ is semisimple; if $B$ is semisimple, then $\ker T=\rad(A)$.
\end{proposition}
\begin{proof}
By Zem\'anek's characterization \cite{zemanek} and $T(\Q(A))=\Q(B)$,
\begin{align*}
 a\in\rad(A)&\iff a+\Q(A)\subseteq\Q(A)\\
 &\iff T(a)+\Q(B)\subseteq\Q(B)\\
 &\iff T(a)\in\rad(B).
\end{align*}
Surjectivity gives $T(\rad(A))=\rad(B)$. The remaining assertions follow from these two identities.
\end{proof}

\begin{proposition}\label{nilkernel}
Let $C$ be a unital Banach algebra and let $\cone\in\{\Nn,\En,\Nil\}$, with $\cone(C)\ne\varnothing$. Put
\[
 H=\{h\in C:\cone(C)+h=\cone(C)\}.
\]
Then the following hold:
\begin{enumerate}
\item $H\subseteq\nilrad(C)$. In particular, every element of $H$ generates a nilpotent two-sided ideal. If an additive map $T:A\to B$ preserves $\cone$ in both directions and $\cone(A)\ne\varnothing$, then $\ker T\subseteq\nilrad(A)$.
\item If $\cone=\Nil$, then
\[
 H=\nilrad(C)=\{h\in C:h+\Nil(C)\subseteq\Nil(C)\}.
\]
\item If $T:A\to B$ is an additive surjection preserving nilpotence in both directions, then
\[
 T^{-1}(\nilrad(B))=\nilrad(A),\qquad T(\nilrad(A))=\nilrad(B).
\]
If $B$ is semiprime, then $\ker T=\nilrad(A)$. In this case $T$ is injective if and only if $A$ is semiprime, or equivalently, $A$ has no nonzero square-zero two-sided ideal. If $A$ is semiprime, then $T$ is bijective and $B$ is semiprime.
\end{enumerate}
\end{proposition}
\begin{proof}
Let $h\in H$. The translation stabilizer is an additive subgroup. Since $z\cone(C)=\cone(C)$ for every $z\in\C^\times$, it is a complex-linear subspace. Similarity invariance of $\cone(C)$ gives similarity invariance of $H$.

\proofstep{Case 1: $\cone=\Nil$.} We have $h\in\Nil(C)$ since $0\in\cone(C)$.

\proofstep{Case 2: $\cone\in\{\Nn,\En\}$.} Fix $q\in\cone(C)$. Then
\[
 (q+th)^{n_0}=0\quad(t\in\C)\quad\Longrightarrow\quad h^{n_0}=0.
\]
Thus $H\subseteq\Nil(C)$ in both cases. The holomorphic map
\[
 f(a)=e^ahe^{-a}-h\qquad(a\in C)
\]
has values in $H$. By the Baire category theorem, one of the closed sets $\{a\in C:f(a)^m=0\}$, $m\ge1$, contains an open ball. Let $a_0$ belong to that ball. For each $a\in C$, the entire function $z\mapsto f(a_0+z(a-a_0))^m$ vanishes near $0$. It therefore vanishes at $z=1$. Thus $f(a)^m=0$ on $C$ for this fixed $m$. Therefore,
\[
 0=\lim_{t\to0}\bigl(t^{-1}f(ta)\bigr)^m=[a,h]^m\qquad(a\in C).
\]
Put $C_0=C/\nilrad(C)$ and $\bar h=h+\nilrad(C)$. The algebra $C_0$ is semiprime and
\[
 \bar h^d=0\text{ for some }d\ge1,\qquad [x,\bar h]^m=0\quad(x\in C_0).
\]
By \cite[Theorem 3]{giambruno}, a derivation of a semiprime ring with nilpotent values of uniformly bounded index is zero. Thus $\ad_{\bar h}=0$. Since $\bar h$ is central and nilpotent, semiprimeness gives $\bar h=0$, so $h\in\nilrad(C)$. For the assertion about $T$, note that $\ker T\subseteq H$ with $C=A$.

For $\cone=\Nil$, we prove the reverse inclusion. Let $I$ be a two-sided ideal with $I^s=\{0\}$. If $h\in I$ and $q^r=0$, then
\[
 (q\pm h)^r\in I\quad\Longrightarrow\quad(q\pm h)^{rs}=0.
\]
Hence $I\subseteq H$. Since $H$ is additive, $\nilrad(C)\subseteq H$. Finally, $h+\Nil(C)\subseteq\Nil(C)$ implies $-h+\Nil(C)\subseteq\Nil(C)$ by multiplication by $-1$. Hence $h+\Nil(C)=\Nil(C)$.

Surjectivity and preservation in both directions give
\begin{align*}
 a\in\nilrad(A)&\iff a+\Nil(A)=\Nil(A)\\
 &\iff T(a)+\Nil(B)=\Nil(B)\\
 &\iff T(a)\in\nilrad(B).
\end{align*}
For the reverse implication in the middle equivalence, use preservation for both $a+q$ and $-a+q$. Surjectivity gives $T(\nilrad(A))=\nilrad(B)$. If $B$ is semiprime, $\nilrad(B)=\{0\}$, so $\ker T=\nilrad(A)$. A nonzero nilpotent ideal has a nonzero square-zero power. Thus $\ker T=\{0\}$ if and only if $A$ is semiprime. Conversely, if $A$ is semiprime, the two identities give $\ker T=\{0\}$ and $\nilrad(B)=\{0\}$.
\end{proof}

\begin{proposition}\label{fixedkernel}
Let $T:A\to B$ be a $\R$-linear surjection preserving $\cone\in\{\Nn,\En\}$ in both directions, with $\cone(A)\ne\varnothing$. Then the following hold:
\begin{enumerate}
\item $\ker T\subseteq\nilrad(A)\cap\spn\cone(A)$ and
\[
 T^{-1}(\spn\cone(B))=\spn\cone(A).
\]
In particular, $A=\spn\cone(A)$ if and only if $B=\spn\cone(B)$. If $T$ is continuous, the same equivalence holds for the norm closures.
\item If either algebra is spanned by its corresponding set, or if $T$ is continuous and the corresponding span is norm-dense in either algebra, then
\[
 \ker T\subseteq\nilrad(A)\cap\mathcal N_{n_0-1}(A).
\]
In particular, $T$ is injective if $n_0=2$, without semiprimeness of either algebra. By (1), semiprimeness of $A$ alone also gives injectivity, without a spanning hypothesis.
\end{enumerate}
\end{proposition}
\begin{proof}
Put $K=\ker T$, $M=\spn\cone(A)$ and $N=\spn\cone(B)$. Proposition~\ref{nilkernel} gives $K\subseteq\nilrad(A)$. Since $K$ is contained in the complex-linear translation stabilizer of $\cone(A)$, for $k\in K$ and $q\in\cone(A)$,
\[
 q+tk\in\cone(A),\qquad (q+tk)^{n_0}=0\quad(t\in\C).
\]
In particular, $k=(q+k)-q\in M$. Thus
\[
 T(M)=N,\qquad T^{-1}(N)=M+K=M.
\]
If $T$ is continuous, the induced map $A/K\to B$ is a Banach-space isomorphism. Since $K\subseteq M$, the quotient map identifies $\overline M/K$ with the closure of $M/K$. This proves (1), including the equivalence for the norm closures.

Comparing the coefficient of $t^{n_0-1}$ above gives
\[
 \sum_{j=0}^{n_0-1}k^jqk^{n_0-1-j}=0\qquad(q\in\cone(A)).
\]
The expression is linear and bounded in $q$. By (1), the spanning hypothesis in (2) holds on $A$. The identity therefore holds at $q=1_A$, giving $n_0 k^{n_0-1}=0$.
\end{proof}

The relation connecting the four preservation properties to Jordan structure is
\begin{equation}\label{comm} [T(a^2),T(a)]=0\qquad(a\in A).
\end{equation}
The proof proceeds as follows:
\[
 \text{Theorem~\ref{gen}}\quad\Longrightarrow\quad\eqref{comm}
 \quad\Longrightarrow\quad T=T(1_A)J.
\]
We use
\[
 [a,x]=ax-xa,\quad L_a(x)=ax,\quad R_a(x)=xa,
 \quad\ad_a=L_a-R_a,\quad\Ad_g(x)=gxg^{-1}.
\]
For linear maps $S,U$ the commutator is $[S,U]=SU-US$.

\begin{theorem}\label{gen}
Let $C$ be a semisimple Banach algebra and let $D:C\to C$ be $\R$-linear with $D^r=0$ for some $r\ge2$. Suppose
\[
 e^{tD}\cone(C)=\cone(C)\quad(t\in\R).
\]
Assume one of the following:
\begin{enumerate}
\item $C=\spn\gencone(C)$;
\item $D$ is bounded and $C=\overline{\spn\gencone(C)}$.
\end{enumerate}
Then $D$ is a complex-linear derivation.
\end{theorem}

The proof of Theorem~\ref{gen} occupies Sections~\ref{repr}--\ref{real}. We first deduce Theorem~\ref{main}. We use the complexification of $C$ regarded as a real algebra:
\[
 C_{\C}=C\oplus\overline C,\qquad \iota_C(a)=(a,\bar a).
\]
Here $\overline C$ is the conjugate algebra, with elements $\bar a$ ($a\in C$), multiplication $\bar a\bar b=\overline{ab}$ and scalar multiplication $\lambda\bar a=\overline{\bar\lambda a}$. Every element of $C_{\C}$ is uniquely of the form $\iota_C(a)+i\iota_C(b)$, $a,b\in C$. For a $\R$-linear map $S:C\to E$, its complexification is the complex-linear map
\[
 S^{\C}(\iota_C(a)+i\iota_C(b))=\iota_E(S(a))+i\iota_E(S(b)).
\]
For Banach algebras the direct sum is equipped with the maximum norm. We shall use the following consequence of \cite[Theorem 2.7]{structure}.

\begin{lemma}\label{centralterm}
Let $B$ be semisimple and $T:A\to B$ a $\R$-linear bijection. Let
\[
 M_A\subseteq\Q(A),\quad M_B\subseteq\Q(B),\qquad T(M_A)=M_B,
\]
where $M_A,M_B$ are invariant under multiplication by nonzero complex scalars. Assume either
\[
 A=\spn M_A,\qquad\text{or}\qquad A=\overline{\spn M_A}\quad(T\text{ continuous}).
\]
If \eqref{comm} holds, then
\[
 T=cJ,\qquad c=T(1_A)\in Z(B)\cap B^\times,
\]
where $J$ is a continuous $\R$-linear Jordan isomorphism. Moreover, there is a central idempotent $e\in B$ with
\[
 eJ(ab)=eJ(a)J(b),\qquad(1-e)J(ab)=(1-e)J(b)J(a).
\]
\end{lemma}
\begin{proof}
The quasinilpotents span both algebras (densely in the continuous case). Neither admits a quotient $M_d(\C)$, $d\ge1$: for a surjective algebra homomorphism $\rho$ onto $M_d(\C)$,
\[
 |\operatorname{tr}(\rho(a))|\le d\,r(a)\le d\|a\|,
\]
so $\operatorname{tr}\circ\rho$ vanishes on the quasinilpotents and hence on the algebra, contrary to $\operatorname{tr}(\rho(1))=d$.

By \cite[Theorem 2.7]{structure},
\[
 T=cJ+\zeta,\qquad c\in Z(B)\cap B^\times,\quad \zeta(A)\subseteq Z(B),
\]
where $J$ is a surjective additive Jordan homomorphism with the stated decomposition. In particular, $J(1_A)=1_B$.

First, suppose $zB\subseteq Z(B)$. Then $z\in Z(B)$. For an irreducible representation $\pi$, write $\pi(z)=\lambda I$ by Schur's lemma. If $\lambda\ne0$, then
\[
 \lambda\pi(b)=\pi(zb)\in\C I\quad(b\in B),
\]
so $\pi$ gives a character of $B$, a contradiction. Thus $\pi(z)=0$ for every $\pi$, and
\[
 zB\subseteq Z(B)\quad\Longrightarrow\quad z=0.
\]
For $s\in\R$, the multiplicative and antimultiplicative parts of $J$ give
\[
 J(sa)=J(s1_A)J(a),\qquad J(s1_A)\in Z(B).
\]
Since $T$ is $\R$-linear,
\[
 c(J(s1_A)-s1_B)J(a)=s\zeta(a)-\zeta(sa)\in Z(B).
\]
By surjectivity, $(J(s1_A)-s1_B)B\subset Z(B)$, so $J(s1_A)=s1_B$. Thus $J$ is $\R$-linear.

The unital surjective complex-linear Jordan homomorphism $J^{\C}:A_{\C}\to B_{\C}$ satisfies
\[
 \sigma(J^{\C}(x))\subseteq\sigma(x)\qquad(x\in A_{\C}).
\]
Since $B_{\C}$ is semisimple, \cite[Theorem 5.5.2]{aupetit} gives
\[
 J^{\C}\text{ bounded}\quad\Longrightarrow\quad J\text{ bounded}.
\]
If $T$ is bounded, then $\zeta=T-cJ$ is bounded.

For $q\in M_A$, $T(q)$ and $cJ(q)$ are commuting quasinilpotents (use spectral inclusion for the complexification of $J$). Thus
\[
 r(\zeta(q))\le r(T(q))+r(cJ(q))=0.
\]
Since $Z(B)\cap\Q(B)=\{0\}$, we have $\zeta(q)=0$. The spanning hypothesis yields $\zeta=0$. Thus $J=c^{-1}T$ is bijective and $c=T(1_A)$.
\end{proof}

\begin{proof}[Proof of Theorem~\ref{main}]
If $\cone=\Q$, use Proposition~\ref{inject}. For the three nilpotence conditions, the spanning hypothesis and surjectivity ensure $\cone(A)\ne\varnothing$, so Proposition~\ref{nilkernel} gives $\ker T\subseteq\nilrad(A)=\{0\}$. Thus
\[
 T(\cone(A))=\cone(B).
\]
If $\cone\ne\Q$, then $\gencone=\cone$ and
\[
 T(\spn\gencone(A))=\spn\gencone(B).
\]
In the dense case $T^{-1}$ is bounded, so the same holds for norm closures.

\proofstep{Case 1: $\cone\ne\Q$, or $\cone=\Q$ with the spanning hypothesis on both algebras.} In these cases the spanning hypothesis holds on both algebras. For $b\in\gencone(B)$ with $b^m=0$, put
\[
 D_b=T^{-1}\ad_bT.
\]
Since $L_bR_b=R_bL_b$ and $L_b^m=R_b^m=0$, the binomial formula gives $\ad_b^{2m-1}=0$. Therefore,
\[
 D_b^{2m-1}=0,\qquad e^{tD_b}=T^{-1}\Ad_{e^{tb}}T\quad(t\in\R).
\]
Similarity invariance of $\cone(B)$ gives $e^{tD_b}\cone(A)=\cone(A)$.
Theorem~\ref{gen} gives the identity
\[
 D_b(xy)=D_b(x)y+xD_b(y)\qquad(b\in\gencone(B),\ x,y\in A).
\]
It is $\R$-linear in $b$. Recall that the real and complex spans of $\gencone(B)$ coincide. In the dense case,
\[
 \|D_b\|\le2\|T^{-1}\|\|T\|\|b\|.
\]
Thus the identity holds for every $b\in B$. With $b=T(a)$,
\[
 D_b(a)=0\ \Longrightarrow\ D_b(a^2)=0\ \Longrightarrow\ [T(a^2),T(a)]=0.
\]
Lemma~\ref{centralterm} with $M_A=\cone(A)$ and $M_B=\cone(B)$ gives $T=T(1_A)J$.

This completes the forward implication for $\cone\ne\Q$. It also treats $\cone=\Q$ when the spanning hypothesis holds on both algebras.

\proofstep{Case 2: $\cone=\Q$ with the spanning hypothesis on only one algebra.} By Case 1, if $C$ satisfies the spanning hypothesis, then for a $\R$-linear bijection $S:C\to C$ (continuous in the dense case),
\[
 S(\Q(C))=\Q(C),\quad S\text{ bijective}\quad\Longrightarrow\quad S=S(1_C)J.
\]

\proofstep{(a) Spanning hypothesis on $A$.} For $g\in B^\times$, put
\[
 S_g=T^{-1}\Ad_g T.
\]
Then $S_g(\Q(A))=\Q(A)$. By the preceding result for maps from $A$ onto itself,
\[
 S_g=M_{c_g}J_g,\qquad M_{c_g}(x)=c_gx,\qquad c_g=S_g(1_A).
\]
Here $c_g\in Z(A)\cap A^\times$ and $J_g$ has the decomposition in Lemma~\ref{centralterm}. We prove $T(1_A)\in Z(B)$.

Fix $q\in\Q(B)$ and take $g=e^q$. By Lemma~\ref{centralterm}, $S_g^{\C}$ is bounded. Since $L_q,R_q$ commute,
\[
 r(\ad_q)=r(L_q-R_q)\le r(L_q)+r(R_q)=0.
\]
By spectral mapping, $\sigma((\Ad_g)^{\C})=\{1\}$. Moreover,
\[
 S_g^{\C}-\lambda I=(T^{\C})^{-1}((\Ad_g)^{\C}-\lambda I)T^{\C}.
\]
The two bounded operators are algebraically bijective for the same $\lambda$. By the bounded inverse theorem, $\sigma(S_g^{\C})=\{1\}$.

Set $Z=Z(A_{\C})$. It is semisimple, since a central quasinilpotent belongs to the radical of $A_{\C}$. On $Z$ the Jordan decomposition gives $W=S_g^{\C}|_Z=M_c\theta$, with $c\in Z^\times$ and $\theta$ an automorphism of $Z$. In particular,
\[
 r(W-I)=0,\qquad W M_z W^{-1}=M_{\theta(z)}\quad(z\in Z).
\]
Let $H=\log W$, using the norm-convergent power series in $W-I$. Spectral mapping gives $r(H)=0$. Since $L_H,R_H$ commute, $r(\ad_H)=0$. Therefore
\[
 e^{\ad_H}=\Ad_W,\qquad \ad_H=\log(\Ad_W).
\]
The multiplier space $\{M_z:z\in Z\}$ is closed (evaluate at $1$) and invariant under $\Ad_W$. The logarithm series and then the exponential series show that
\[
 e^{tH}M_z e^{-tH}=M_{z(t)}\quad(t\in\C),\qquad
 z(t)=(e^{tH}M_z e^{-tH})(1).
\]
For each character $\chi$ of $Z$, the entire function $\chi(z(t))$ takes its values in
\[
 \sigma_Z(z(t))=\sigma(M_{z(t)})=\sigma(M_z)=\sigma_Z(z).
\]
Liouville's theorem and separation by characters give $z(t)=z$. At $t=1$ this yields $WM_z=M_zW$ for every $z$. Hence $W=M_{W(1)}$. As $r(W-I)=0$ and $Z$ is semisimple, $W(1)=1$.

For every $q\in\Q(B)$ and $t\in\R$,
\[
 S_{e^{tq}}(1_A)=1_A\quad\Longrightarrow\quad e^{tq}T(1_A)e^{-tq}=T(1_A).
\]
Taking the derivative at $t=0$,
\[
 [q,T(1_A)]=0\quad(q\in\Q(B)).
\]
Since $B=\overline{\spn\Q(B)}$,
\[
 T(1_A)\in Z(B)\quad\Longrightarrow\quad S_g(1_A)=1_A\quad(g\in B^\times).
\]
Thus every $S_g$ is Jordan. For $a\in A$, choose $g=\lambda1_B+T(a)$ with $|\lambda|>\|T(a)\|$. Then
\[
 S_g(a)=a\ \Longrightarrow\ S_g(a^2)=a^2\ \Longrightarrow\ [T(a^2),T(a)]=0.
\]
Apply Lemma~\ref{centralterm}.

\proofstep{(b) Spanning hypothesis on $B$.} Apply (a) to $T^{-1}:B\to A$ (which is bounded in the continuous case). Write $T^{-1}=dK$ by the preceding argument. Then
\[
 T(a)=K^{-1}(d^{-1}a)=K^{-1}(d^{-1})K^{-1}(a)\qquad(a\in A).
\]
Here $d\in Z(A)\cap A^\times$. The decomposition of $K^{-1}$ into homomorphic and antihomomorphic parts justifies the second equality. Thus $K^{-1}(d^{-1})$ is central and invertible, and equals $T(1_A)$.

\proofstep{Converse.} Let $T=cJ$ have the stated form. The complexification of $J$ is a surjective complex-linear Jordan isomorphism onto the semisimple algebra $B_{\C}$. By \cite[Theorem 5.5.2]{aupetit}, $J$ is bounded; so is $J^{-1}$ by the bounded inverse theorem. Since $J$ preserves powers,
\[
 T(a)^m=c^mJ(a^m)\qquad(m\ge1).
\]
Centrality and invertibility of $c$ give
\[
 T(a)^m=0\iff a^m=0,\qquad
 \frac{\|a^m\|}{\|J^{-1}\|\,\|c^{-m}\|}
 \le\|T(a)^m\|\le\|J\|\,\|c^m\|\,\|a^m\|.
\]
The equivalence preserves all nilpotency indices. Taking $m$th roots in the bounds gives $r(a)/r(c^{-1})\le r(T(a))\le r(c)r(a)$, which proves the quasinilpotence assertion. Also $T=cJ$ is continuous.
\end{proof}

\begin{proposition}\label{onebijective}
Let $T:A\to B$ be a $\R$-linear bijection preserving $\cone\in\{\Nn,\En,\Nil\}$ in both directions. Assume the spanning hypothesis of Theorem~\ref{main}, or its norm-dense version with $T$ continuous. If either algebra is semisimple, then both are semisimple and
\[
 T=cJ,\qquad c=T(1_A)\in Z(B)\cap B^\times,
\]
where $J:A\to B$ is a continuous $\R$-linear Jordan isomorphism.
\end{proposition}
\begin{proof}
By interchanging $T$ and $T^{-1}$ if necessary, assume $A$ semisimple. The spanning hypothesis holds on both algebras. For $b\in\cone(B)$, Theorem~\ref{gen} applied to $D_b=T^{-1}\ad_bT$ gives that $D_b$ is a complex-linear derivation, as in the proof of Theorem~\ref{main}. By the spanning hypothesis, $D_b$ is a complex-linear derivation for all $b\in B$.

Let $z\in Z(B)\cap\Nil(B)$ and set $U=T^{-1}L_zT$. Both $U$ and $U^2$ are nilpotent $\R$-linear maps. For $j=1,2$,
\[
 e^{tU^j}=T^{-1}L_{e^{tz^j}}T,\qquad e^{tU^j}\cone(A)=\cone(A)\quad(t\in\R).
\]
Theorem~\ref{gen} gives that $U$ and $U^2$ are derivations. Comparing the two Leibniz identities,
\[
 U(x)U(y)=0,\qquad U(x)U(yw)=U(x)yU(w)=0
 \quad(x,y,w\in A).
\]
Taking $w=x$ gives $U(x)AU(x)=\{0\}$. Semiprimeness gives $U(x)=0$ for every $x\in A$. Thus $L_z=TUT^{-1}=0$ and $z=L_z(1_B)=0$. Hence
\begin{equation}\label{centrenilzero}
 Z(B)\cap\Nil(B)=\{0\}.
\end{equation}

Define the antisymmetric map
\[
 \beta(x,y)=T^{-1}[T(x),T(y)]=D_{T(x)}(y)\quad(x,y\in A).
\]
Since each $D_b$ is a complex-linear derivation, $\beta$ is a complex-linear derivation in each variable. Expansion of $\beta(xu,yv)$, first in the first variable and then in the second, gives
\begin{align*}
 \beta(xu,yv)&=x\beta(u,y)v+xy\beta(u,v)+\beta(x,y)vu+y\beta(x,v)u,\\
 \beta(xu,yv)&=x\beta(u,y)v+\beta(x,y)uv+yx\beta(u,v)+y\beta(x,v)u.
\end{align*}
Subtracting the common terms gives
\[
 \beta(x,y)[u,v]=[x,y]\beta(u,v).
\]
Replace $u$ by $au$. Using $[au,v]=a[u,v]+[a,v]u$ and $\beta(au,v)=a\beta(u,v)+\beta(a,v)u$, cancel the terms containing $[a,v]u$ to obtain
\begin{equation}\label{biderel}
 \beta(x,y)a[u,v]=[x,y]a\beta(u,v)\qquad(x,y,a,u,v\in A).
\end{equation}

Put
\[
 I=\{x\in A:xA\beta(A,A)=\{0\}\}.
\]
Then $I$ is a closed two-sided ideal. The two-sided ideal generated by the commutators of $A$ is $A$: otherwise its closure is a proper ideal and the resulting commutative unital Banach algebra admits a character. This contradicts the spanning hypothesis, since every character vanishes on nilpotents. For $x\in I$, $[x,y]\in I$ and \eqref{biderel} gives
\[
 \beta(x,y)A[u,v]=\{0\}\quad(u,v\in A)
 \quad\Longrightarrow\quad\beta(x,y)=0.
\]
Consequently, $T(I)\subseteq Z(B)$.

Let $x\in I$ and choose $t\ne0$ small enough that $g=1+tx$ is invertible. For $q\in\cone(A)$,
\[
 gqg^{-1}-q\in I,\qquad T(gqg^{-1})-T(q)\in Z(B).
\]
The two images are nilpotent and commute, since their difference is central. Their difference is therefore nilpotent and vanishes by \eqref{centrenilzero}. Injectivity gives $gq=qg$, hence $[x,q]=0$. The spanning hypothesis gives $I\subseteq Z(A)$. Since $xa\in I$ for all $a\in A$,
\[
 x[a,b]=[xa,b]=0\qquad(a,b\in A).
\]
A central $x$ therefore annihilates the ideal generated by the commutators, which is $A$. Thus $I=0$.

By \eqref{biderel},
\[
 [T(x),T(y)]=0\quad\Longrightarrow\quad[x,y]\in I=\{0\}.
\]
In particular,
\[
 [T^{-1}(b),T^{-1}(b^2)]=0\quad(b\in B).
\]
Lemma~\ref{centralterm}, applied to $T^{-1}$ with the semisimple range $A$, gives $T^{-1}=dK$, where $K:B\to A$ is a continuous $\R$-linear Jordan isomorphism and $d\in Z(A)\cap A^\times$. By the decomposition in that lemma,
\[
 T(a)=K^{-1}(d^{-1}a)=K^{-1}(d^{-1})K^{-1}(a).
\]
Here $K^{-1}(d^{-1})\in Z(B)\cap B^\times$ and equals $T(1_A)$. The $\R$-linear Jordan isomorphism $K$ preserves quasinilpotence in both directions (by complexification and spectral invariance). Zem\'anek's identity gives $K(\rad(B))=\rad(A)=\{0\}$. Thus $B$ is semisimple. The bounded inverse theorem gives continuity of $T$. The case initially interchanging $T$ and $T^{-1}$ follows by the same inverse formula.
\end{proof}

\begin{corollary}\label{onesidenil}
Let $T:A\to B$ be a $\R$-linear surjection satisfying the hypotheses of Theorem~\ref{main}, except for semisimplicity, with $\cone\in\{\Nn,\En,\Nil\}$. Assume one of the following:
\begin{enumerate}
\item $A$ is semisimple;
\item $B$ is semisimple and $\cone\in\{\mathcal N_2,\mathcal N_2^{\mathrm{ex}}\}$.
\end{enumerate}
Then $T$ preserves $\cone$ in both directions if and only if $T=cJ$, where $c=T(1_A)\in Z(B)\cap B^\times$ and $J:A\to B$ is a continuous $\R$-linear Jordan isomorphism. In this case both algebras are semisimple.
\end{corollary}
\begin{proof}
\textbf{Case 1: $A$ semisimple.} Proposition~\ref{nilkernel} gives injectivity for all three nilpotence conditions, since the spanning hypothesis ensures $\cone(A)\ne\varnothing$.

\proofstep{Case 2: $B$ semisimple and $n_0=2$.} Proposition~\ref{fixedkernel} gives injectivity for $\cone\in\{\mathcal N_2,\mathcal N_2^{\mathrm{ex}}\}$ without semisimplicity of $A$.

In both cases $T$ is bijective. Proposition~\ref{onebijective} gives the asserted form and semisimplicity of both algebras. The converse follows from $(cJ(a))^m=c^mJ(a^m)$ for every $m\ge1$.
\end{proof}

\begin{corollary}\label{onesidesemi}
Let $A,B$ be Banach algebras, at least one semisimple, and $T:A\to B$ a $\R$-linear surjection. Assume one of the following:
\begin{enumerate}
\item $A=\spn\Nil(A)$ or $B=\spn\Nil(B)$;
\item $T$ is continuous and either $A=\overline{\spn\Nil(A)}$ or $B=\overline{\spn\Nil(B)}$.
\end{enumerate}
Then
\[
 a\in\Q(A)\quad\Longleftrightarrow\quad T(a)\in\Q(B)\qquad(a\in A)
\]
if and only if $B$ is semisimple and
\[
 T=cJ,\qquad c=T(1_A)\in Z(B)\cap B^\times,
\]
where $J:A\to B$ is a continuous unital $\R$-linear Jordan epimorphism with $\ker J=\rad(A)$. In particular, $J$ is an isomorphism if $A$ is semisimple.
\end{corollary}
\begin{proof}
Suppose $T$ preserves quasinilpotence in both directions. By Proposition~\ref{inject},
\[
 \rad(B)=\{0\},\qquad\ker T=\rad(A).
\]
Let $p:A\to A/\rad(A)$ be the quotient map. Define the $\R$-linear bijection
\[
 \widetilde T:A/\rad(A)\to B,\qquad \widetilde T(p(a))=T(a).
\]
Since $\sigma(p(a))=\sigma(a)$,
\[
 p(a)\in\Q(A/\rad(A))\iff T(a)\in\Q(B).
\]

If the spanning hypothesis holds on $A$, use
\[
 p(\Nil(A))\subseteq\Nil(A/\rad(A)),\qquad p(A)=A/\rad(A).
\]
Thus the hypothesis holds on the quotient. If the spanning hypothesis holds on $B$, it is unchanged. In the dense case, $\|\widetilde T\|\le\|T\|$ by the quotient norm. Theorem~\ref{main} gives
\[
 \widetilde T=c\widetilde J,\qquad c=\widetilde T(p(1_A))=T(1_A).
\]
Take $J=\widetilde J\circ p$. Then $\ker J=\rad(A)$.

\proofstep{Converse.}
We have $J=\widetilde J\circ p$ with $\widetilde J$ a $\R$-linear Jordan isomorphism. Hence
\[
 a\in\Q(A)\iff p(a)\in\Q(A/\rad(A))
 \iff\widetilde J(p(a))\in\Q(B)\iff cJ(a)\in\Q(B).
\]
\end{proof}

\begin{corollary}
Let $A,B$ be semisimple Banach algebras.
\begin{enumerate}
\item If one of $A,B$ is a unital $C^*$-algebra without tracial states and $\cone\in\{\Nn,\Nil,\Q\}$, Theorem~\ref{main} applies without assuming continuity.
\item Under either hypothesis of Theorem~\ref{main}, every preserver has a central idempotent $e\in B$ with
\[
 eT(ia)=ieT(a),\qquad(1-e)T(ia)=-i(1-e)T(a)\quad(a\in A).
\]
Thus $eT$ is complex-linear and $(1-e)T$ is conjugate-linear.
\end{enumerate}
\end{corollary}
\begin{proof}
By \cite[Lemma 3]{mathieu}, a unital $C^*$-algebra $C$ without tracial states satisfies
\[
 C=\spn\mathcal N_2(C)\subseteq\spn\gencone(C)\quad(\cone\ne\En).
\]
For the second assertion, put $u=J(i1_A)$. The decomposition of $J$ gives
\[
 u\in Z(B),\qquad J(ia)=uJ(a),\qquad u^2=-1_B.
\]
Set $e=(1_B-iu)/2$. Then
\[
 e^2=e,\qquad eu=ie,\qquad(1_B-e)u=-i(1_B-e).
\]
It follows that $eT(ia)=ieT(a)$ and $(1_B-e)T(ia)=-i(1_B-e)T(a)$.
\end{proof}
\section{Irreducible representations and polynomial orbits}\label{repr}
Throughout Sections~\ref{repr}--\ref{real}, $C$ is the semisimple Banach algebra of Theorem~\ref{gen}. We distinguish the following two hypotheses:
\[
 C=\spn\gencone(C)\quad\text{(algebraic case)},\qquad
 C=\overline{\spn\gencone(C)},\ D\text{ bounded}\quad\text{(dense case)}.
\]
In the dense case, extensions of linear identities use continuity of the maps involved.

For the proof we use an auxiliary set $\hull(C)$. The distinction between the exact-index case and the other three cases is essential: polynomial continuation may decrease the nilpotency index.

\proofstep{Case 1: $\cone\in\{\Nn,\Nil,\Q\}$.} Put $\hull(C)=\cone(C)$.

\proofstep{Case 2: $\cone=\En$.} Put
\[
 \hull(C)=\{x\in C:P(x)=0\text{ for every }P\in\mathfrak I\},
\]
where $\mathfrak I$ is the set of complex scalar-valued polynomials vanishing on $\En(C)$. By a polynomial we mean a map of the form
\[
 P(x)=c_0+\sum_{j=1}^m F_j(x,\ldots,x),
\]
with $F_j:C^j\to\C$ complex-multilinear. In the dense case the $F_j$ are continuous. Thus
\[
 \En(C)\subseteq\hull(C)\subseteq\Nn(C).
\]
The second inclusion follows by using the polynomials $x\mapsto\ell(x^{n_0})$ for $\ell\in C^*$. Composition with scalar multiplication and similarity gives
\[
 z\hull(C)\subseteq\hull(C)\quad(z\in\C),\qquad
 g\hull(C)g^{-1}=\hull(C)\quad(g\in C^\times)
\]
for every choice of $\cone$. (For $\En$, $0\in\hull(C)$ by restriction to the line through any element of $\En(C)$.) We always have $\hull(C)\subseteq\Q(C)$.

Write $\testcone(C)=\hull(C)\cap\mathcal N_2(C)$. We call its members square-zero test elements. For $p\in\testcone(C)$ and $a\in C$,
\[
 p(1+zpa)=p\quad\Longrightarrow\quad p(1+zpa)^{-1}=p,
\]
whence
\[
 (1+zpa)p(1+zpa)^{-1}=p+zpap
\]
for small $z$. Polynomial continuation (Lemma~\ref{continue} below) gives $p+zpap\in\testcone(C)$ for every $z$. For $w\ne0$,
\[
 wp+pap=w(p+w^{-1}pap)\in\testcone(C).
\]
Continuation at $w=0$ gives
\[
 \C p+pCp\subseteq\testcone(C).
\]
Also, if $p^2=0$ (not necessarily in $\hull(C)$) and $q\in\hull(C)$, then
\[
 z^2\Ad_{1+p/z}(q)=z^2q+z[p,q]-pqp\in\hull(C)\qquad(z\ne0).
\]
Continuation at zero gives $pqp\in\testcone(C)$.

Let $\pi:C\to\B(X)$ run through the continuous unital algebraically irreducible representations; $X$ may depend on $\pi$. For a map $U:C\to C$, write $\pi U=\pi\circ U$. Since $C$ is semisimple,
\[
 \bigcap_\pi\ker\pi=\{0\}.
\]
By Jacobson density \cite[Theorem 4.2.5]{aupetit}, for independent $x_1,\dots,x_k\in X$,
\[
 \forall y_1,\dots,y_k\in X\quad\exists a\in C:\quad\pi(a)x_j=y_j\quad(1\le j\le k).
\]
By density,
\[
 \dim X=d<\infty\quad\Longrightarrow\quad\pi(C)=\B(X)\simeq M_d(\C).
\]
The trace argument in Lemma~\ref{centralterm} excludes this quotient. Thus $\dim X=\infty$.

We use the exponential form of Sinclair's density theorem \cite[Corollary 4.2.6]{aupetit}: for independent lists $(x_j)_{j=1}^k$ and $(y_j)_{j=1}^k$,
\[
 \exists a\in C:\quad\pi(e^a)x_j=y_j\quad(1\le j\le k).
\]
Indeed, on the finite-dimensional span of both lists choose an invertible linear map $U$ with $Ux_j=y_j$. Choose a logarithm $L$ of $U$ and use Jacobson density to obtain $\pi(a)|_{\spn\{x_j,y_j:1\le j\le k\}}=L$.
We use Vesentini's theorem \cite{ves}: for holomorphic $h:\Omega\to C$, $\Omega\subseteq\C$ connected and open,
\[
 z\longmapsto\log r(h(z))
\]
is subharmonic (with $\log0=-\infty$). A polar set is locally contained in the $-\infty$ set of a nontrivial subharmonic function. In particular,
\[
 r(h(z))=0\ (z\in E),\quad E\subseteq\Omega\text{ nonpolar}\quad\Longrightarrow\quad r(h(z))=0\ (z\in\Omega).
\]

\begin{lemma}\label{continue}
Let $\Omega\subseteq\C$ be a connected open set. Let $h:\Omega\to C$ be polynomial, or holomorphic in the dense case. If $E\subseteq\Omega$ is nonpolar, then
\[
 h(E)\subseteq\hull(C)\quad\Longrightarrow\quad h(\Omega)\subseteq\hull(C).
\]
For $\cone\ne\En$, $h$ may also be holomorphic in the algebraic case.
\end{lemma}
\begin{proof}
\textbf{Case 1: $\cone=\Nn$.} The identity theorem gives
\[
 h(z)^{n_0}=0\ (z\in E)\quad\Longrightarrow\quad h^{n_0}\equiv0.
\]
\proofstep{Case 2: $\cone=\En$.} Fix $P\in\mathfrak I$. The scalar function $P\circ h$ is polynomial or holomorphic as appropriate, so
\[
 P(h(z))=0\ (z\in E)\quad\Longrightarrow\quad P\circ h\equiv0.
\]
Hence $h(\Omega)\subseteq\hull(C)$.

\proofstep{Case 3: $\cone=\Nil$.} Let $E$ be the given nonpolar (hence uncountable) set. Then
\[
 E\subseteq\bigcup_{m\ge1}\{z:h(z)^m=0\}.
\]
Unless $h^m\equiv0$, its zero set is discrete (apply a continuous linear functional to a nonzero value of $h^m$) and hence countable. A countable union of countable sets cannot contain $E$. Thus $h^m\equiv0$ for some $m$.

\proofstep{Case 4: $\cone=\Q$.} Vesentini's theorem gives $r(h(z))=0$ throughout $\Omega$.
\end{proof}

\begin{lemma}\label{p3}
The family
\[
 \mathcal P=\{\pi:\operatorname{rank}\pi(p)\ge3\text{ for some }p\in\mathcal N_2(C)\}
\]
is separating, that is, $\bigcap_{\pi\in\mathcal P}\ker\pi=\{0\}$.
\end{lemma}
\begin{proof}
Let $I$ be a two-sided ideal (closed in the dense case) containing no nonzero square-zero element. Fix $a\in\Nil(C)$. Suppose $a^jI=0$, $j\ge2$. For $b\in I$,
\[
 (a^{j-1}ba^{j-1})^2=a^{j-1}ba^{2j-2}ba^{j-1}=0.
\]
Since $a^{j-1}ba^{j-1}\in I$, it is zero. Thus $a^{j-1}Ia^{j-1}=0$. Put $v=a^{j-1}b$. Then
\[
 vCv\subseteq a^{j-1}Ia^{j-1}b=\{0\}.
\]
Semiprimeness gives $v=0$, so $a^{j-1}I=0$. Descending induction, starting with $a^j=0$, gives $aI=0$. Therefore $CI=0$ by the spanning hypothesis and $I=0$.

Suppose $I=\bigcap_{\pi\in\mathcal P}\ker\pi\ne0$. By the preceding argument and semisimplicity,
\[
 s=\max\{\operatorname{rank}\pi(p):p\in I,\ p^2=0,\ \pi\text{ irreducible}\}\in\{1,2\}.
\]
Choose $p,\pi_0$ attaining $s$. Write $P=\pi_0(p)$ and take $s$ independent chains $Py_i=x_i$, $Px_i=0$. Choose $a\in C$ with $\pi_0(a)x_i=y_i$ and $\pi_0(a)y_i=0$. Put $h=pa+ap\in I$ and $r=2s$. Then
\[
 \operatorname{rank}\pi(h)\le r\quad(\pi\text{ irreducible}),\qquad
 \pi_0(h)x_i=x_i,\quad \pi_0(h)y_i=y_i.
\]
In particular, $V_0=\ran\pi_0(h)$ has dimension $r$.

Take a central polynomial $f$ for $M_r(\C)$ with zero constant term and a nonzero value \cite{formanek}. For every $H=\pi(h)$, set $V=\ran H$. Each $H\pi(b)$ has range in $V$. On $V$ the polynomial $f$ takes scalar values: use the upper-left matrix corner in $M_r(\C)$ when $\dim V<r$. The zero constant term makes this corner evaluation valid.

At $\pi_0$, the restrictions $\pi_0(hb)|_{V_0}$ exhaust $\End(V_0)$ by density. Choose $b_1,\ldots,b_k$ so that $z=f(hb_1,\ldots,hb_k)$ acts on $V_0$ as $\lambda I$, $\lambda\ne0$. For every $c\in C$ put
\[
 t=[z,hc]\in I .
\]
In every irreducible representation, $\pi(t)$ has range in $V$ and vanishes on $V$. Hence $t^2=0$ by separation. Finally, choose $r$ vectors independent modulo $V_0$. By density choose $c$ so that $\pi_0(hc)$ kills $V_0$ and maps these vectors onto a basis of $V_0$. Since $\ran\pi_0(z)\subseteq V_0$, we obtain
\[
 \pi_0(t)=\lambda\pi_0(hc),\qquad \operatorname{rank}\pi_0(t)=r>s .
\]
This contradicts the definition of $s$.
\end{proof}

For $\pi\in\mathcal P$ write
\[
 \mathcal M_\pi=\{p\in\testcone(C):\operatorname{rank}\pi(p)\ge3\}.
\]
Fix $\pi\in\mathcal P$. We show
\[
 \exists s\in\testcone(C):\quad\operatorname{rank}\pi(s)\ge3.
\]
\proofstep{Case 1: $\cone\in\{\Nn,\Nil,\Q\}$.} Use Lemma~\ref{p3} and $\testcone(C)=\mathcal N_2(C)$.

\proofstep{Case 2: $\cone=\En$.} Choose $p^2=0$ with $P=\pi(p)$ of rank at least three.

If all $\pi(q)$, $q\in\gencone(C)$, had finite rank, the spanning hypothesis (and continuity of $\pi$ in the dense case) would give
\[
 I_X\in\overline{\spn\{\pi(q):q\in\gencone(C)\}}
 \subseteq\overline{\{F\in\B(X):\operatorname{rank}F<\infty\}},
\]
which is impossible on infinite-dimensional $X$: the norm closure of the finite-rank operators consists of compact operators. Choose $q\in\gencone(C)$ with $Q=\pi(q)$ of infinite rank.

Choose $u_1,u_2,u_3$ so that the six vectors $u_i,Qu_i$ are independent. Indeed, after each choice let $E$ be the span of all $Q^ju_i$ chosen so far, $j\ge0$. This space is finite-dimensional and $Q$-invariant. The induced operator on $X/E$ is a nonzero nilpotent, since $Q$ has infinite rank. Thus some $u+E,Qu+E$ are independent. Repeat this three times and put $w_i=Qu_i$.

Similarly choose independent chains $Py_i=x_i$, $Px_i=0$ for $1\le i\le3$. By density choose $g\in C^\times$ such that
\[
 \pi(g)u_i=x_i,\qquad \pi(g)w_i=y_i.
\]
With $q'=gqg^{-1}$, put $s=pq'p$. By the preceding continuation argument, $s\in\testcone(C)$, and
\[
 \pi(s)y_i=P\pi(q')Py_i=P\pi(q')x_i=Py_i=x_i.
\]
Thus $\operatorname{rank}\pi(s)\ge3$.

Fix $\pi$ and $p\in\testcone(C)$ with $P=\pi(p)$, $\operatorname{rank}P\ge d\ge1$.
First, for any nilpotent $Q\in\B(X)$ with $Q^m=0$,
\[
 \ker Q^{j+1}/\ker Q^j\longrightarrow\ker Q,
 \qquad x+\ker Q^j\longmapsto Q^jx
 \quad(0\le j<m)
\]
is injective. If $\dim\ker Q<\infty$, then
\[
 \dim X=\dim\ker Q^m\le m\dim\ker Q<\infty,
\]
a contradiction. In particular $\dim\ker P=\infty$.

Let $1\le k\le d$ and let $(x_1,\dots,x_k,y_1,\dots,y_k,z_1,\dots,z_l)$ be independent in $X$. Choose independent $v_1,\dots,v_k\in\ran P$ and $u_i$ with
\[
 Pu_i=v_i,\qquad Pv_i=0\quad(1\le i\le k).
\]
If $\sum_i\alpha_i u_i+\sum_i\beta_i v_i=0$, applying $P$ gives
\[
 \sum_i\alpha_i v_i=0\quad\Longrightarrow\quad\alpha_i=\beta_i=0\quad(1\le i\le k).
\]
Choose $w_1,\dots,w_l\in\ker P$ independent modulo $\spn\{u_i,v_i:1\le i\le k\}$. By density choose $g\in C^\times$ with
\[
 \pi(g)u_i=x_i,\quad\pi(g)v_i=y_i,\quad\pi(g)w_j=z_j.
\]
Set $p'=gpg^{-1}$ and $P'=\pi(p')$. Then
\[
 p'\in\testcone(C),\qquad\operatorname{rank}P'=\operatorname{rank}P\ge d,
\]
\[
 P'x_i=y_i,\quad P'y_i=0,\quad P'z_j=0.
\]
Thus we can prescribe up to $d$ independent chains and any additional independent vectors in the kernel.

Let
\[
 G_d=\langle 1+p':p'\in\testcone(C),\ \operatorname{rank}\pi(p')\ge d\rangle\subseteq C^\times,
\]
where the brackets denote the subgroup generated by the indicated elements. The group depends on the fixed representation $\pi$. Since $(1+p')^{-1}=1-p'$ and $-p'\in\testcone(C)$, every element of $G_d$ is a finite product of the indicated factors. We show that $\pi(G_d)$ realizes every change of finite independent lists.
Let $(x_i)_{i=1}^k$ and $(y_i)_{i=1}^k$ be independent. Put
\[
 E=\spn\{x_i,y_i:1\le i\le k\},\qquad F=E\oplus\C w\quad(w\notin E).
\]
Choose $U\in GL(E)$ with $Ux_i=y_i$. Here $GL(E)$ is the group of invertible linear maps on $E$, and $SL(F)$ the subgroup on $F$ of determinant one. Define $\widetilde U\in SL(F)$ by
\[
 \widetilde U|_E=U,\qquad \widetilde Uw=(\det U)^{-1}w,\qquad\det\widetilde U=1.
\]
The special linear group $SL(F)$ is generated by the elementary transvections $I_F+\lambda E_{ij}$, $i\ne j$. Fix a basis $(e_j)$ of $F$. For $\lambda\ne0$, prescribe one chain as above:
\[
 P'e_j=\lambda e_i,\qquad P'e_l=0\quad(l\ne j).
\]
Then $\pi(1+p')|_F=I_F+\lambda E_{ij}$. Consequently,
\[
 \widetilde U=\prod_{j=1}^m(I_F+\lambda_j E_{i_j k_j})
 =\pi\left(\prod_{j=1}^m(1+p_j)\right)\bigg|_F.
\]
In particular, some $g\in G_d$ satisfies $\pi(g)x_i=y_i$ for all $i$.

For $g=\prod_{j=1}^m(1+p_j)\in G_d$, put
\[
 g(z)=\prod_{j=1}^m(1+zp_j),\qquad
 g(z)^{-1}=\prod_{j=m}^1(1-zp_j).
\]
Then $g(0)=1$, $g(1)=g$, and $z\mapsto g(z)ag(z)^{-1}$ is polynomial for each $a\in C$.
Let $\mathcal O=\{gag^{-1}:g\in G_d\}$ be the orbit of some $a\in C$. Let $F_1,\dots,F_l$ be polynomial maps on this orbit, possibly vector-valued. Assume
\[
 \forall i\ \exists a_i\in\mathcal O:\quad F_i(a_i)\ne0.
\]
Suppose $a_0$ satisfies the first $j$ tests and $a_1$ the next one. Choose $h\in G_d$ with $a_1=ha_0h^{-1}$. Along
\[
 a(z)=h(z)a_0h(z)^{-1},\quad a(0)=a_0,\quad a(1)=a_1,
\]
each of $F_1(a(z)),\dots,F_{j+1}(a(z))$ is a nonzero polynomial. Indeed,
\[
 F_i(a(0))\ne0\ (i\le j),\qquad F_{j+1}(a(1))\ne0.
\]
A nonzero vector-valued polynomial has finitely many zeros (compose with a linear functional nonzero on one coefficient). Choose
\[
 z\notin\bigcup_{i=1}^{j+1}\{w:F_i(a(w))=0\}.
\]
Induction gives $a\in\mathcal O$ with $F_i(a)\ne0$ for all $i$. For the full similarity orbit, tests witnessed by finite prescriptions under $\pi$ are attainable by $G_d$ itself. We use exterior products, for example
\[
 x_1,\dots,x_k\text{ independent}\iff x_1\wedge\cdots\wedge x_k\ne0.
\]

We shall also use the following consequence of the three-chain prescription. Fix $q\in C$ and subspaces $E,V\subset X$ of dimension at least three. Let $L$ be a linear map on $C$ with values in a complex vector space. Then
\begin{equation}\label{meet}
 \bigl(\pi(g)E\cap V\ne0\ \Longrightarrow\ L(gqg^{-1})=0\quad(g\in C^\times)\bigr)
 \quad\Longrightarrow\quad L(q)=0 .
\end{equation}
If $E\cap V\ne0$, take $g=1$. Otherwise choose independent $u_1,u_2,u_3\in E$ and independent $v_1,v_2,v_3\in V$. Put $w_j=(v_j-u_j)/j$. The six vectors $u_j,w_j$ are independent. Choose $p\in\mathcal M_\pi$ with $\pi(p)u_j=w_j$ and $\pi(p)w_j=0$. For $g_t=1+tp$ we have $\pi(g_j)u_j=v_j$. The polynomial $L(g_tqg_t^{-1})$ has degree at most two and vanishes at $1,2,3$. Its value at zero is $L(q)=0$.

\begin{lemma}\label{orbit}
Fix $\pi$ and a group $G\subseteq C^\times$ realizing all changes of finite independent lists under $\pi$. Let $\Phi(t)$ be polynomial with linear operator coefficients, or holomorphic in operator norm. Assume
\[
 \Phi(t)\hull(C)\subseteq\hull(C),\qquad\Phi(t)=I+t^kE+O(t^{k+1}),\quad k\ge1.
\]
In the polynomial case the expansion means equality of coefficients through degree $k$. In the holomorphic case it is in operator norm. Suppose
\[
 \pi(E(a))=U\pi(a)+\pi(a)V+\chi(a)I+R(a),
 \qquad R(gag^{-1})=R(a)\quad(g\in G),
\]
where $U,V\in\B(X)$, $\chi:C\to\C$ and $R:C\to\B(X)$ are linear. In the dense case assume $R$ continuous. Then $R(C)\subset\C I$.
\end{lemma}
\begin{proof}
\textbf{Case 1: $\pi(q)\ne0$.} Take $q\in\gencone(C)$ and let $Q=\pi(q)$ have index $l$. Write $F=\pi(E(q))$. Then
\[
 \pi(\Phi(t)q)=Q+t^kF+O(t^{k+1}),\qquad Q^l=0.
\]
Consequently, the holomorphic extension at zero of $t^{-k}(\pi(\Phi(t)q))^l$ is
\[
 S=\sum_{j=0}^{l-1}Q^jFQ^{l-1-j}\in\Q(\B(X))
\]
by Vesentini's theorem. For $x\in\ker Q$,
\[
 Sx=Q^{l-1}R(q)x.
\]
Suppose $R(q)\notin\C I$. Choose $x\in X$ with $x,R(q)x$ independent. By the hypothesis on $G$, choose $g\in G$ such that, for $q'=gqg^{-1}$ and $Q'=\pi(q')$,
\[
 Q'x=0,\qquad (Q')^{l-1}R(q)x=x.
\]
Since $R(q')=R(q)$, the corresponding coefficient satisfies $S'x=x$, a contradiction. Thus $R(q)\in\C I$.

\proofstep{Case 2: $\pi(q)=0$.} Division by $t^k$ gives $F=\pi(E(q))\in\Q(\B(X))$. For $q'=gqg^{-1}$,
\[
 \pi(E(q'))-F=(\chi(q')-\chi(q))I.
\]
Both operators are quasinilpotent and differ by a scalar, hence $\pi(E(q'))=F$. Since $\pi(q)=0$, the coefficient of $t^k$ in $\pi(\Phi(t)\Ad_g\Phi(t)q)$ is
\[
 \pi(g)F\pi(g)^{-1}+\pi(E(q'))=\pi(g)F\pi(g)^{-1}+F.
\]
Division by $t^k$ and Vesentini's theorem give a quasinilpotent operator. If $F\ne0$, choose $x,y$ such that
\[
 y\wedge Fy\ne0,\qquad x\wedge(x-Fx)\ne0.
\]
Choose $g\in G$ with $\pi(g)y=x$ and $\pi(g)Fy=x-Fx$. Then
\[
 (\pi(g)F\pi(g)^{-1}+F)x=x,
\]
a contradiction. Thus $F=0$, so $R(q)=-\chi(q)I$. In both cases $R(\gencone(C))\subseteq\C I$. The spanning hypothesis gives $R(C)\subseteq\C I$.
\end{proof}

Suppose $R:C\to\B(X)$ is linear, continuous in the dense case, and
\[
 R(p)=0\quad(p\in\testcone(C),\ \operatorname{rank}\pi(p)\ge d).
\]
For such $p$ and nilpotent $a$, write
\[
 0=R(e^{ta}pe^{-ta})=R(p)+tR([a,p])+O(t^2).
\]
Hence $R([a,p])=0$. By the spanning hypothesis,
\[
 R([a,p])=0\quad(a\in C),\qquad R(pap)=R([p,ap])=0.
\]
Hence
\[
 R((1+tp)a(1-tp))=R(a)+tR([p,a])-t^2R(pap)=R(a).
\]
Thus $R$ is invariant under the group generated by these transvections. We use this observation with Lemma~\ref{orbit}.

\section{Square-zero test elements}\label{square}
Until Section~\ref{real}, we consider complex-linear maps $D:C\to C$ satisfying, for some $r\ge2$,
\begin{equation}\label{Dconditions}
 D^r=0,\qquad e^{tD}\hull(C)=\hull(C)\quad(t\in\C).
\end{equation}
Here $e^{tD}=\sum_{j=0}^{r-1}t^jD^j/j!$; in the dense case $D$ is bounded. For $n\in\testcone(C)$ write
\[
 K_n(a)=nD(nan)n,\qquad J_n(a)=nD([n,a])n-[n,D(nan)].
\]

\begin{lemma}\label{tangent}
For every $D$ satisfying \eqref{Dconditions} and $n\in\testcone(C)$, $nD(n)n=0$ and $K_n=0$.
\end{lemma}
\begin{proof}
Let $m\in\testcone(C)$. Since $e^{tD}m\in\hull(C)\subseteq\Q(C)$,
\[
 w=\left.t^{-1}(e^{tD}m)^2\right|_{t=0}=mD(m)+D(m)m\in\Q(C)
\]
by Vesentini's theorem (the value at zero is the holomorphic extension).
For $g\in C^\times$ commuting with $m$, put
\[
 H(t)=e^{tD}\Ad_g e^{-tD}\Ad_{g^{-1}}.
\]
Then $H(t)=I+t(D-\Ad_gD\Ad_{g^{-1}})+O(t^2)$ and $H(t)m\in\hull(C)$.
The same argument gives
\[
 w-gwg^{-1}=\left.t^{-1}(H(t)m)^2\right|_{t=0}\in\Q(C).
\]
Suppose $mD(m)m\ne0$. Choose an irreducible $\pi$ and $\xi\in\ran\pi(m)$ with $\eta=\pi(w)\xi\ne0$. Since $m^2=0$,
\[
 w m=mD(m)m,\qquad \eta\in\ran\pi(m).
\]
The vectors $\xi,\eta$ are independent, since $\pi(w)$ is quasinilpotent. Choose $b\in C$ by density so that
\[
 \pi(mb)\xi=0,\qquad \pi(mb)\eta=\xi.
\]
Put $h=mb+bm$ and $g=1+\varepsilon h$, where $0<|\varepsilon|\|h\|<1$. Then $hm=mh$, and
\[
 \pi(g)\xi=\xi,\quad \pi(g)\eta=\eta+\varepsilon\xi,
 \quad \pi(w-gwg^{-1})\xi=-\varepsilon\xi.
\]
This contradicts $w-gwg^{-1}\in\Q(C)$. Thus $mD(m)m=0$.

For $a\in C$, let $m_t=n+tnan\in\testcone(C)$. The two factorizations
\[
 m_t=(1+tna)n=n(1+tan)
\]
give
\[
 0=m_tD(m_t)m_t=(1+tna)\,nD(n+tnan)n\,(1+tan).
\]
Both outer factors are invertible for small $t$. Comparing the coefficient of $t$ in $nD(n+tnan)n=0$ gives $nD(nan)n=0$.
\end{proof}

\begin{lemma}\label{quad}
For $n\in\testcone(C)$ put $A_n=\ad_n$. Then
\[
 \Ad_{1+zn}D\Ad_{1-zn}=D+z[A_n,D]+z^2P,
 \qquad P=\tfrac12[A_n,[A_n,D]].
\]
Moreover $J_n=0$ and $P$ satisfies \eqref{Dconditions}.
\end{lemma}
\begin{proof}
Since $A_n^2(x)=-2nxn$ and $A_n^3=0$, multiplication of $e^{zA_n}De^{-zA_n}$ gives
\[
 D+z[A_n,D]+z^2P+z^3J_n+z^4K_n.
\]
Lemma~\ref{tangent} gives $K_n=0$. The leading coefficient $E$ of degree $l$ in this polynomial satisfies \eqref{Dconditions}. Indeed, $H(w)=w^le^{A_n/w}De^{-A_n/w}$ extends polynomially to $H(0)=E$. For $w\ne0$,
\[
 H(w)^r=0,\qquad e^{tH(w)}\hull(C)=\hull(C).
\]
The first identity extends to zero by polynomiality. For the second apply Lemma~\ref{continue} to $\sum_{j=0}^{r-1}(tH(w))^jx/j!$, $x\in\hull(C)$, and use both signs of $t$.

Write $U=J_n$ and $W=nC+Cn$. Direct substitution gives
\[
 U(C)\subseteq W,\quad U(nx)=-K_n(x),\quad U(xn)=K_n(x),\quad
 nU(x)=K_n(x)=-U(x)n.
\]
Thus $U(W)=0$, $nU(C)=U(C)n=0$, and $U^2=0$. The coefficient argument gives $(I+tU)\hull(C)=\hull(C)$, also when $U=0$.

For small $s,t$, set $g=1+sna$, $h=1+tbn$, $k=gh^{-1}$. Then
\[
 \Ad_k U\Ad_{k^{-1}}(x)=gU(hxg)h .
\]
Indeed, $hg^{-1}-h\in nC$ and $gh^{-1}-g\in Cn$. Thus the two inputs of $U$ differ by an element of $W$. On its output the extra factors cancel by $nU(C)=U(C)n=0$. The conjugated map satisfies \eqref{Dconditions}. Apply Lemma~\ref{tangent} at $q\in\testcone(C)$ and take the coefficient of $s^2t^2$. This gives the single identity
\begin{equation}\label{cubic_test}
 qna\,U(bnqna)\,bnq=0\qquad(a,b\in C).
\end{equation}

Let $\pi$ be irreducible with $N=\pi(n)$ of rank at least two. By Sinclair density, a conjugate $q$ of $n$ reverses two chains of $N$. Put $m=nqn$, $M=\pi(m)$, $S=\pi(qn)$, $R=\pi(nq)$, and $F=\pi U$. Each of $M,S,R$ has rank at least two.

If a linear map $L$ satisfies $L(b)\pi(b)R=0$ for all $b$, then $L=0$. Indeed, if $\pi(b)$ kills $0\ne v\in\ran R$, polarization gives $L(b)\pi(c)v=0$ for all $c$, hence $L(b)=0$. Every $b$ is a sum of two such elements: choose independent $v,w\in\ran R$ and prescribe $\pi(b_1)v=0$, $\pi(b_1)w=\pi(b)w$.

Apply this to $L(b)=S\pi(a)F(bma)$ in \eqref{cubic_test}. Polarizing the resulting identity in $a$ gives
\[
 S\pi(d)F(bma)=-S\pi(a)F(bmd).
\]
Apply the formula first with $b$ replaced by $bmc$, then with $d$ replaced by $cmd$. The right sides agree, so
\[
 S\pi(d)F(bmcma)=S\pi(c)M\pi(d)F(bma).
\]
If $w=F(bma)\xi\ne0$, put $u=F(bmcma)\xi$. Independent $u,w$ would allow $\pi(d)w=0$ and $S\pi(d)u\ne0$. Thus $u=\alpha_c w$ and density gives $S\pi(c)M=\alpha_c S$ for all $c$. Evaluation at a vector $v$ with $Mv\ne0$ would give $\ran S\subseteq\C Sv$, a contradiction.

Hence $F$ vanishes on the ideal $I_m$ spanned by $CmC$. The image of $I_m$ under $\pi$ realizes all finite prescriptions: fix $My\ne0$, send independent $x_i$ to $\delta_{ij}y$ by $\pi(a_j)$ and send $My$ to the desired $j$th value by $\pi(b_j)$, then sum $b_jma_j$. Consequently the group $g\in C^\times$ with $g-1\in I_m$ realizes all changes of independent lists. Indeed, prescribe a logarithm of the change on their finite-dimensional span by $\pi(b)$, $b\in I_m$, and take $g=e^b$; $e^b-1\in bC$. For such $g$, $F(gxg^{-1})=F(x)$. Lemma~\ref{orbit} applied to $I+tU$ gives $F(C)\subseteq\C I_X$. Since $NF(C)=0$, $F=0$. We have proved
\begin{equation}\label{large_cubic}
 \pi J_n=0\quad\text{if }\operatorname{rank}\pi(n)\ge2,
 \qquad n\in\testcone(C).
\end{equation}
The same conclusion holds if $\pi(n)=0$, since $J_n(C)\subseteq nC+Cn$.

Suppose $J_n(a_0)\ne0$. Choose $\pi_0$ detecting it and let $I$ be the two-sided ideal generated by $J_n(C)$. Every irreducible $\rho$ with $\rho(I)\ne0$ has $\operatorname{rank}\rho(n)=1$. The image $\pi_0(I)$ realizes arbitrary finite prescriptions by the ideal argument above, using any element of $I$ detected by $\pi_0$. Choose $v=nbn$, $b\in I$, with $\pi_0(v)\ne0$. In every irreducible representation $\rho$, either $\rho(v)=0$ or $\rho(v)$ is a nonzero scalar multiple of the rank-one operator $\rho(n)$.

We construct $s\in C$ with $sn=ns=0$, $s^k=0$ and a chain of length $k$ in $\pi_0$, for any prescribed $k\ge2$. In each representation with $\rho(v)\ne0$ write $\rho(v)=u\otimes f$ and $\tau_c=f(\rho(c)u)$. Here $f(u)=0$. For $a,c_1,\ldots,c_l,d\in C$ we have
\[
 \tau_{c_1}\cdots\tau_{c_l}\,\rho(avd)=\rho(avc_1v\cdots c_lvd).
\]
The word on the right also vanishes in every representation killing $v$.

Choose $b_0$ with $\tau_{b_0}=1$ at $\pi_0$. In each representation under consideration form the column vectors and functionals
\[
 x_1=u,\quad x_i=\tau_{b_0}\rho(a_i)u-\tau_{a_i}\rho(b_0)u\ (2\le i\le k),
 \qquad y_j=f\rho(d_j)\ (1\le j\le k).
\]
All $x_i$ belong to $\ker f$. At $\pi_0$, the space $\ker f$ is infinite-dimensional. By density choose $\pi_0(a_i)u$ there so that $u,\pi_0(a_2)u,\ldots,\pi_0(a_k)u$ are independent. There $x_i=\pi_0(a_i)u$ for $i\ge2$. Choose $w$ with $f(w)=1$ at $\pi_0$ and prescribe $\pi_0(d_j)x_i=\delta_{ji}w$. Thus $y_j(x_i)=\delta_{ji}$ there.

Let $L$ have columns $x_i$, let $R$ have rows $y_j$, and put $G=RL$. Thus $L:\C^k\to X_\rho$ and $R:X_\rho\to\C^k$, where $X_\rho$ is the representation space. Take the Jordan block $J$ with $Je_1=0$ and $Je_i=e_{i-1}$ for $i>1$. Set
\[
 S_\rho=LJ\operatorname{adj}(G)R .
\]
Every entry of $G$ is a polynomial in the $\tau_c$; for example,
\[
 y_j(x_i)=\tau_{b_0}\tau_{d_ja_i}-\tau_{a_i}\tau_{d_jb_0}\quad(i\ge2).
\]
Moreover,
\[
 \begin{aligned}
 x_1\otimes y_j&=\rho(vd_j),\\
 x_i\otimes y_j&=\tau_{b_0}\rho(a_ivd_j)-\tau_{a_i}\rho(b_0vd_j)\quad(i\ge2).
 \end{aligned}
\]
Write $S_\rho=\sum_{i,j}(J\operatorname{adj}(G))_{ij}(x_i\otimes y_j)$. Each matrix coefficient is a polynomial in the $\tau_c$. The preceding word identity replaces every monomial times $\rho(avd)$ by the image of a word in $C$. Taking the same finite sum of words in $C$ gives a single $s\in C$ with
\[
 \rho(s)=S_\rho\quad(\rho(v)\ne0),\qquad \rho(s)=0\quad(\rho(v)=0).
\]
Since $\operatorname{adj}(G)G=G\operatorname{adj}(G)=(\det G)I$, with $\delta=\det G$ we have
\[
 S_\rho^j=\delta^{j-1}LJ^j\operatorname{adj}(G)R\quad(j\ge1),
 \qquad f S_\rho=0,\qquad S_\rho u=\delta LJe_1=0 .
\]
For $\rho(v)\ne0$, the operator $\rho(n)$ is a scalar multiple of $u\otimes f$. Hence $\rho(n)S_\rho=S_\rho\rho(n)=0$. For $\rho(v)=0$ we have $\rho(s)=0$. Separation gives $s^k=0$ and $ns=sn=0$. At $\pi_0$ we have $G=I$ and $S_{\pi_0}L=LJ$. In particular,
\[
 S_{\pi_0}^{k-1}x_k=x_1\ne0.
\]

Take $d=n_0$ for the prescribed-index conditions and $d=2$ otherwise. Use $k=2d$ and put $q=s^2$, $p=q^{d-1}$. Then
\[
 q^d=p^2=0,\qquad \operatorname{rank}\pi_0(p)\ge2,\qquad
 (n+zp)^2=0\quad(z\in\C).
\]
For $\cone\ne\En$ this already gives $n+zp\in\testcone(C)$.
\proofstep{Exact index.} Since $nq=qn=np=pn=pq=qp=0$ and $n^2=p^2=q^d=0$,
\[
 (n+zp+wq)^d=n^d+z^dp^d+w^dq^d=0\qquad(z,w\in\C).
\]
For fixed $z$, its $(d-1)$st power is a polynomial in $w$ with leading coefficient $p\ne0$. Thus $n+zp+wq$ has exact index $d$ off a finite set. Every polynomial defining $\hull(C)$ vanishes along this line, including at $w=0$. Hence $n+zp\in\testcone(C)$ in this case as well.

Two independent images of $\pi_0(p)$ show, by their exterior product, that $\operatorname{rank}\pi_0(n+zp)\ge2$ except for finitely many $z$. By \eqref{large_cubic}, $\pi_0(J_{n+zp}(a_0))=0$ at all these parameters. This is a polynomial in $z$, even for unbounded $D$. Its value at zero contradicts the choice of $\pi_0$. Thus $J_n=0$. Applying the highest-coefficient argument to the remaining quadratic term gives \eqref{Dconditions} for $P$ (also when $P=0$).
\end{proof}

\section{Two local identities}\label{local}
Fix $\pi\in\mathcal P$. We use the local identities on $\mathcal M_\pi$.
\begin{proposition}\label{sand}
Let $\pi\in\mathcal P$, $n\in\mathcal M_\pi$, $N=\pi(n)$ and $T=\pi(D(n))$. There exists $\lambda\in\C$ such that for every $a\in C$, with $A=\pi(a)$,
\begin{align}
 \pi(D(nan))N&=NA(T+\lambda I)N,&
 N\pi(D(nan))&=N(T+\lambda I)AN.\label{sandwich}
\end{align}
\end{proposition}
\begin{proof}
Write $d=D(n)$. For $p\in\Nil(C)$ put $n_t=e^{tp}ne^{-tp}$. Then $n_t\in\testcone(C)$ and $n_tD(n_t)n_t=0$. Taking the coefficient of $t$ gives
\[
 [p,n]dn+nD([p,n])n+nd[p,n]=0.
\]
Use $n^2=0$, $ndn=0$, and the spanning hypothesis to replace $p$ by $a\in C$:
\[
 nD([n,a])n=ndan-nadn.
\]
Since $J_n=0$,
\begin{equation}\label{diff}
 nD([n,a])n=[n,D(nan)]=ndan-nadn.
\end{equation}
Put $F(a)=D(nan)-dan-nad$. Then $[n,F(a)]=0$.
For $b\in C$ put $s=nbn$ and $n_t=n+ts\in\testcone(C)$. For small $t$ set
\[
 a_t=(1+tbn)^{-1}a(1+tnb)^{-1}.
\]
Then $n_ta_tn_t=nan$. By \eqref{diff}, $[n_t,F_t]=0$, where
\[
 F_t=D(nan)-D(n_t)(1+tbn)^{-1}an-na(1+tnb)^{-1}D(n_t).
\]
Here $F_0=F(a)$ and $D(n_t)=d+tD(s)$. Since $n_ta_tn_t=nan$, no varying rational expression is passed through $D$. Thus
\[
 -F'_0=(D(s)-dbn)an+na(D(s)-nbd).
\]
Differentiating the commutator and using $n^2=0$ gives
\[
 [s,F(a)]=[n,-F'_0]=n[F(b),a]n .
\]

Put $V=\ran N$, $A_a=N\pi(a)|_V$, and $B_a=\pi(F(a))|_V$. The $A_a$ realize every finite prescription on independent vectors of $V$: lift the prescribed images through $N$ and apply Jacobson density in $X$. Since $[n,F(a)]=0$,
\[
 \pi(F(a))N=N\pi(F(a)),\qquad\pi(F(a))(V)\subseteq V.
\]
For $v=Nx\in V$, applying $[s,F(a)]=n[F(b),a]n$ to $x$ gives
\[
 A_bB_av-B_aA_bv=B_bA_av-A_aB_bv.
\]
Thus
\begin{equation}\label{pair}
 [A_b,B_a]=[B_b,A_a],\qquad [A_a,B_a]=0.
\end{equation}

Give $C$ the associative product $a*b=anb$, so $A_{a*b}=A_aA_b$. By \eqref{pair},
\[
 \beta(a,b)=[B_a,A_b]=[A_a,B_b].
\]
The first formula gives the Leibniz rule in $b$, the second in $a$, with left and right actions through $A$. Expanding $\beta(a*c,b*d)$ in the two orders and subtracting gives
\[
 \beta(a,b)[A_c,A_d]=[A_a,A_b]\beta(c,d).
\]
Replace $c$ by $e*c$ and cancel the terms ending in $A_c$, using the same identity at $(a,b,e,d)$. Thus
\[
 \beta(a,b)A_e[A_c,A_d]=[A_a,A_b]A_e\beta(c,d).
\]
Fix $c,d,v$ with $w=[A_c,A_d]v\ne0$; such a choice follows by prescribing two noncommuting matrix units on a plane in $V$. Choose an algebraic functional $h$ with $h(w)=1$. For each $x\in V$, prescribe $A_e=x\otimes h$ on $\spn\{w,\beta(c,d)v\}$. Evaluation at $v$ gives
\[
 [B_a,A_b]=\lambda[A_a,A_b],\qquad \lambda=h(\beta(c,d)v) .
\]
Thus $B_a-\lambda A_a$ commutes with all $A_b$. By density it is scalar, say $\mu(a)I$, with $\mu$ linear. Since $[n,F(a)]=0$ and $ndn=0$,
\begin{align}
 \pi(D(nan))N&=NA(T+\lambda I)N+\mu(a)N,\nonumber\\
 N\pi(D(nan))&=N(T+\lambda I)AN+\mu(a)N.\label{mu}
\end{align}
In the bounded case, evaluate the first equality at a fixed $x$ with $Nx\ne0$ to obtain continuity of $\mu$.
The map $P$ from Lemma~\ref{quad} satisfies
\[
 P(a)=-nD(a)n-[n,D([n,a])]-D(nan).
\]
Using \eqref{diff} and \eqref{mu} gives
\begin{align}
 \pi(P(a))N&=-N(T+\lambda I)AN-\mu(a)N,\nonumber\\
 N\pi(P(a))&=-NA(T+\lambda I)N-\mu(a)N.\label{pmu}
\end{align}
Fix $0\ne v\in V$ and put $E_v=\{a:\pi(a)v\in\C v\}$. Since $N(T+\lambda I)v=0$, the first identity in \eqref{pmu} gives
\[
 a\in E_v\quad\Longrightarrow\quad \pi(P(a))v=-\mu(a)v .
\]
Hence $P(E_v)\subseteq E_v$. If $q\in\hull(C)$ and $\pi(q)v=0$, then $e^{tP}q\in E_v\cap\hull(C)$. Its image is quasinilpotent and preserves $\C v$, so $\pi(e^{tP}q)v=0$. The coefficient of $t$ gives $\mu(q)=0$.

For $q\in\gencone(C)$, take $E=\ker\pi(q)$ in \eqref{meet}. This kernel is infinite-dimensional since $\pi(q)$ is nilpotent on $X$. The preceding argument applies to each conjugate of $q$ whose kernel meets $V$. Thus $\mu(q)=0$. The spanning hypothesis gives $\mu=0$.
\end{proof}

Fix $n\in\mathcal M_\pi$, $N=\pi(n)$. We use one consequence of \eqref{meet}. Let $R:C\to\B(X)$ be linear, continuous in the dense case. Suppose
\begin{equation}\label{ann}
 R(m)N=R(m)M=0\quad(m\in\mathcal M_\pi,\ M=\pi(m)).
\end{equation}
For nilpotent $a$, compare the linear coefficients at $e^{ta}me^{-ta}$ in both identities. This gives
\[
 R([a,m])N=0,\qquad R([a,m])M=-R(m)\pi(a)M .
\]
The spanning hypothesis extends the identity to every $a\in C$. If $0\ne v\in\ran M\cap\ran N$, it gives $R(m)\pi(a)v=0$ for every $a$. Density gives $R(m)=0$. Apply \eqref{meet} with $q=m$, $E=\ran M$, $V=\ran N$ and $L=R$. We conclude that
\begin{equation}\label{vanish}
 R(m)=0\qquad(m\in\mathcal M_\pi).
\end{equation}

\begin{proposition}\label{quadid}
Let $\pi\in\mathcal P$ and $n\in\mathcal M_\pi$. With $N=\pi(n)$ and $d=D(n)$, the coefficient of \eqref{sandwich} satisfies
\begin{equation}\label{anti}
 N\pi(d)+\pi(d)N=-2\lambda N.
\end{equation}
\end{proposition}
\begin{proof}
Put $P=\tfrac12[\ad_n,[\ad_n,D]]$. Set
\[
 U=N(\pi(d)+\lambda I),\qquad V=(\pi(d)+\lambda I)N.
\]
By \eqref{sandwich}, the two identities \eqref{pmu} hold with $\mu=0$. Since $NU=VN=0$, they give
\[
 R(a)=\pi(P(a))+U\pi(a)+\pi(a)V
 \quad\text{satisfies}\quad NR(a)=R(a)N=0.
\]
Apply the first identity in \eqref{sandwich} to $P$ at $m\in\mathcal M_\pi$, with coefficient $\nu$. Write $M=\pi(m)$ and $A=\pi(a)$. Substitute $\pi(P(a))=R(a)-UA-AV$ and multiply on the left by $N$. Since $NR(C)=NU=0$ and $M^2=0$, the terms $-NMAMVM$ cancel, giving
\[
 NMA(R(m)+\nu I)M=0\qquad(a\in C).
\]
If $NM\ne0$, density gives $(R(m)+\nu I)M=0$. Multiplication by $N$ gives $\nu NM=0$, hence $R(m)M=0$. Every $m$ has a conjugate whose range meets $X\setminus\ker N$. Polynomial interpolation therefore gives $R(m)M=0$ for every $m\in\mathcal M_\pi$. Now \eqref{ann}--\eqref{vanish} give $R(m)=0$ on $\mathcal M_\pi$.

By the observation after Lemma~\ref{orbit}, $R$ is invariant under $G_3$. Applying Lemma~\ref{orbit} to $e^{tP}$ gives $R(C)\subseteq\C I$. Since $NR(a)=0$ and $N\ne0$, we have $R=0$.

Since $N\pi(d)N=0$ and $N^2=0$,
\[
 U^2=V^2=0,\qquad \pi(P(a))=-U\pi(a)-\pi(a)V.
\]
The left and right multiplications commute, so iteration gives
\[
 \pi(e^{tP}a)=(I-tU)\pi(a)(I-tV).
\]
For every square-zero test element $m$, this is quasinilpotent at $a=m$. Conjugate by the invertible $I-tU$ to obtain
\[
 MC_t\in\Q(\B(X)),\qquad C_t=(I-tV)(I-tU).
\]
If $C_t\xi,\xi$ were independent, choose a square-zero test element $m$ with $MC_t\xi=\xi$, $M\xi=0$. Then $MC_t$ has eigenvalue $1$, a contradiction. Hence $C_t\in\C I$ for every $t$. As
\[
 C_t=I-t(U+V)+t^2VU,
\]
we have $U+V\in\C I$. But $(U+V)N=0$ and $N\ne0$, so $U+V=0$. This gives \eqref{anti}.
\end{proof}
\section{The Lie identity}\label{lie}
Put
\[
 F_D(x,y)=D([x,y])-[D(x),y]-[x,D(y)],\qquad B_x=[D,\ad_x]-\ad_{D(x)}.
\]
Thus $B_x(y)=F_D(x,y)=-B_y(x)$.

\begin{proposition}\label{lieprop}
For every $D$ satisfying \eqref{Dconditions} and every $\pi\in\mathcal P$ there is a scalar $\kappa$ such that
\begin{equation}\label{lieid}
 \pi(F_D(x,y))-\kappa[\pi(x),\pi(y)]\in\C I \qquad(x,y\in C).
\end{equation}
\end{proposition}
\begin{proof}
Let $\mathcal L$ be the complex-linear span of the maps satisfying \eqref{Dconditions}. In the dense case, take the operator-norm closure of this span in $\B(C)$. Fix $n\in\mathcal M_\pi$ with $N=\pi(n)$. By \eqref{anti}, the coefficient $\lambda$ is determined by
\[
 -2\lambda N=N\pi(D(n))+\pi(D(n))N.
\]
Choose $x\in X$ and $\ell\in X^*$ with $\ell(Nx)=1$. Then
\[
 \lambda=-\tfrac12\ell\bigl((N\pi(D(n))+\pi(D(n))N)x\bigr).
\]
This is linear in $D$, and continuous in the operator norm. Thus \eqref{sandwich} and \eqref{anti} hold for all $D\in\mathcal L$, with this same coefficient.

Fix $D$ satisfying \eqref{Dconditions} and $b\in\Nil(C)$. Then
\[
 e^{-tD}\ad_b e^{tD}\in\mathcal L\quad(t\in\C),
\]
since it is conjugate to $\ad_b$, which satisfies \eqref{Dconditions}. This expression is polynomial in $t$. Its linear coefficient gives $[\ad_b,D]\in\mathcal L$.

By the spanning hypothesis (and continuity of $b\mapsto\ad_b$ in the dense case),
\[
 [D,\ad_b]\in\mathcal L,\quad \ad_{D(b)}\in\mathcal L
 \quad\Longrightarrow\quad B_b\in\mathcal L\qquad(b\in C).
\]

Fix $n\in\mathcal M_\pi$, $N=\pi(n)$, and put $G(a)=\pi(F_D(n,a))$. Applying \eqref{anti} to $B_a$ at $n$ gives a linear functional $\alpha_n$ such that
\begin{equation}\label{alpha}
 NG(a)+G(a)N=\alpha_n(a)N .
\end{equation}
It is continuous in the bounded case. Write
\[
 S_n(a)=G(a)-\tfrac12\alpha_n(a)I,\qquad NS_n(a)+S_n(a)N=0 .
\]
For $m\in\mathcal M_\pi$, $M=\pi(m)$, put $T=G(m)$. Applying \eqref{sandwich} and \eqref{anti} to $B_n$ at $m$ gives
\begin{align*}
 G(mam)M&=MA(T+\lambda I)M, & MG(mam)&=M(T+\lambda I)AM,\\
 M(T+\lambda I)&=-(T+\lambda I)M, & A&=\pi(a).
\end{align*}
Multiply \eqref{alpha} for $mam$ on both sides by $M$. With $R=MNM$ and $V=(T+\lambda I)M$, this yields
\begin{equation}\label{element}
 RAV-VAR=\alpha_n(mam)R .
\end{equation}
Suppose $R\ne0$. If $Ry=0$, then $RAVy=0$ for every $a$, so density gives $Vy=0$. If $Ry,Vy$ were independent, choose $A$ with $ARy=y$ and $AVy=0$. Equation~\eqref{element} would give $-Vy=\alpha_n(mam)Ry$, a contradiction. Thus $Ry\mapsto Vy$ is well defined on $\ran R$ and preserves every line. By linearity it is scalar. Hence $V\in\C R$.
By antisymmetry, $\pi(F_D(m,n))=-T$. The local anticommutator at $m$ gives $2\lambda=\alpha_m(n)$, and therefore $V=-S_m(n)M$.

Interchange $n,m$. For the linear maps
\[
 f(a)=S_n(a)N,\qquad g(a)=N\pi(a)N
\]
we obtain $f(m)\in\C g(m)$ whenever $g(m)\ne0$. Hence
\[
 f(m)\wedge g(m)=0\qquad(m\in\mathcal M_\pi).
\]
When $g(m)\ne0$, write $f(m)=c_mg(m)$. For $p\in\mathcal M_\pi$ put $h=[p,m]$. The coefficient of $t$ in the wedge identity along $(1+tp)m(1-tp)$ gives
\[
 (f(h)-c_mg(h))\wedge g(m)=0.
\]
Interchanging $m,p$ changes $h$ to $-h$. Hence, whenever $g(m),g(p)\ne0$,
\[
 (c_m-c_p)g([p,m])\in\spn\{g(m),g(p)\}.
\]
It suffices to find a common $p$ for which $g(m),g(p),g([p,m])$ are independent, for each of two prescribed $m$ with $g(m)\ne0$.

First fix one such $m$ and write $M=\pi(m)$. Choose independent $v,w\in\ran N$ with $NMv\ne0$. Choose $u$ with $Nu,NMv$ independent. If
\[
 av+bw+cMv+du=0,
\]
then $cNMv+dNu=0$, so $c=d=0$ and $a=b=0$. Put $E=\spn\{v,w,Mv,u\}$. Choose $z\in\ker N\setminus E$ and set $s=u+z$. Then $s\notin E$ and $Ns=Nu\ne0$. The two chains $(Mv,u)$, $(w,s)$ and the additional vector $v$ are independent. On the orbit of a fixed member of $\mathcal M_\pi$, prescribe $P=\pi(p)$ by
\[
 PMv=u,\quad Pw=s,\quad Pu=Ps=Pv=0.
\]
Take $N\xi=v$ and $N\eta=w$. Then
\[
 g(m)\xi=NMv,\qquad g(p)\xi=0,\qquad
 g([p,m])\xi=Nu,\qquad g(p)\eta=Ns\ne0.
\]
If $ag(m)+bg(p)+cg([p,m])=0$, evaluation at $\xi$ gives $aNMv+cNu=0$, hence $a=c=0$. Evaluation at $\eta$ gives $bNs=0$, so $b=0$. The exterior product of these three operators is polynomial in $p$. The simultaneous-orbit argument in Section~\ref{repr} therefore gives one $p$ for both prescribed elements. Their coefficients equal $c_p$.

Denote the common value by $-\gamma_n$. For every $m\in\mathcal M_\pi$, a conjugate of $m$ reverses a chain of $N$, so that $g$ is nonzero there. Polynomial interpolation along the corresponding orbit path yields
\[
 S_n(m)N=-\gamma_n NMN\qquad(m\in\mathcal M_\pi).
\]

Put $S=S_n(m)$ and $d=(\alpha_n(m)+\alpha_m(n))/2$. Since $S=-S_m(n)-dI$, the same identity at $m$ gives
\[
 SM=\gamma_m MNM-dM,\qquad MS=-\gamma_m MNM-dM.
\]
Thus $0=M(NS+SN)M=-2dMNM$. If $(NM)^2\ne0$, then $d=0$ and $S$ anticommutes with $N,M$. Consequently
\[
 -\gamma_n NMNM=SNM=NMS=-\gamma_m NMNM,
\]
so $\gamma_n=\gamma_m$. Given two test elements, a conjugate of a fixed test can reverse one chain of each separately. Both nonvanishing conditions are polynomial, so the simultaneous-orbit argument gives a common test comparing their coefficients. Write $\gamma$ for the common value.

Set $H(a)=S_n(a)-\gamma[\pi(a),N]$. Then $NH(a)+H(a)N=0$. For every $m\in\mathcal M_\pi$ we have $H(m)N=0$. The formula for $SM$ gives $H(m)M=0$ when $(NM)^2\ne0$, hence for all $m\in\mathcal M_\pi$ by interpolation. Equations~\eqref{ann}--\eqref{vanish} give $H(m)=0$ on $\mathcal M_\pi$, so $H$ is invariant under $G_3$ by the observation following Lemma~\ref{orbit}.

Both $D$ and $\ad_n$ are nilpotent. The polynomial family
\[
 \Phi(t)=e^{tD}e^{t\ad_n}e^{-tD}e^{-t\ad_n}
 =I+t^2[D,\ad_n]+O(t^3)
\]
preserves $\hull(C)$. Its leading coefficient satisfies, with $A=\pi(a)$,
\[
 \pi([D,\ad_n](a))=[\pi(D(n))-\gamma N,A]+\tfrac12\alpha_n(a)I+H(a).
\]
Lemma~\ref{orbit} gives $H(C)\subseteq\C I$. Anticommutation with $N\ne0$ gives $H=0$. Hence \eqref{lieid} holds with $\kappa=-\gamma$ for $x\in\mathcal M_\pi$ and $y\in C$.

Put $L_0=\spn\mathcal M_\pi$. Let
\[
 L=\begin{cases}L_0,&\text{algebraic case},\\ \overline{L_0},&\text{dense case}.\end{cases}
\]
For nilpotent $a$ and $p\in\mathcal M_\pi$,
\[
 e^{ta}pe^{-ta}\in L\quad(t\in\C).
\]
The polynomial coefficient of $t$ gives $[a,p]\in L$. By the spanning hypothesis,
\[
 [C,L]\subseteq L.
\]
Put $G(x,y)=\pi(F_D(x,y))-\kappa[\pi(x),\pi(y)]$. Then $G(L,C)\subseteq\C I$. For $p\in L$, the Jacobi identity gives
\begin{align*}
 0={}&[\pi(p),G(x,y)]-[\pi(x),G(p,y)]+[\pi(y),G(p,x)]\\
    &-G([p,x],y)+G([p,y],x)-G([x,y],p).
\end{align*}
For this identity, put $F(x)=\pi(D(x))+\kappa\pi(x)$. Then
\[
 G(x,y)=F([x,y])-[\pi(x),F(y)]+[\pi(y),F(x)].
\]
Substitution into the preceding six-term expression gives zero by the Jacobi identity. Since $[C,L]\subseteq L$ and $G(L,C)\subseteq\C I$, it follows that
\[
 [\pi(p),G(x,y)]\in\C I\quad(p\in L).
\]
By Wintner's theorem \cite{wintner}, this commutator is zero. If $K=G(x,y)$ is nonscalar, choose $v$ with $v,Kv$ independent. Choose $p\in\mathcal M_\pi$ with
\[
 \pi(p)Kv=v,\qquad\pi(p)v=0.
\]
Then $p\in L$ and $[\pi(p),K]v=v$, a contradiction. Thus $G(x,y)\in\C I$ for every $x,y$.
\end{proof}

\section{Nilpotent maps and derivations}\label{real}
\begin{proof}[Proof of Theorem~\ref{gen} in the complex-linear case]
Let $z\in Z(C)$ and $y\in C$. By \eqref{lieid},
\[
 \pi(F_D(z,y))=-[\pi(D(z)),\pi(y)]\in\C I
 \qquad(\pi\in\mathcal P).
\]
Wintner's theorem gives $\pi([D(z),y])=0$. Separation gives $D(z)\in Z(C)$. Thus $D(Z(C))\subseteq Z(C)$.

On the algebraic tensor product $C\otimes C$ put
\[
 b(x\otimes y)=[x,y],\qquad \Delta=D\otimes I+I\otimes D,
 \qquad W=b^{-1}(Z(C)).
\]
For $u=\sum_i x_i\otimes y_i\in W$, equation~\eqref{lieid} gives
\[
 \pi\bigl(D(b(u))-b(\Delta u)\bigr)
 =\sum_i\pi(F_D(x_i,y_i))\in\kappa_\pi\pi(b(u))+\C I=\C I .
\]
Since $D(b(u))$ is central, separation gives $\Delta u\in W$. Now $\Delta^{2r-1}=0$ by the binomial formula. Therefore $e^{t\Delta}W\subseteq W$ and
\[
 e^{t\Delta}=L(t)\otimes L(t),\qquad L(t)=e^{tD}.
\]
If $[x,y]=0$, then $x\otimes y\in W$. Hence $[L(t)x,L(t)y]$ is central. Its image in each separating irreducible representation is a scalar commutator and vanishes by Wintner's theorem. Taking $y=x^2$ gives $[L(t)x,L(t)(x^2)]=0$.

Apply Lemma~\ref{centralterm} to $L(t)$ with $M_A=M_B=\hull(C)$. Then
\[
 L(t)=c_tJ_t,\qquad c_t=L(t)1_C\in Z(C)\cap C^\times.
\]
For each irreducible $\pi$, write $\pi(c_t)=f_\pi(t)I$. Since $L(t)=\sum_{j=0}^{r-1}t^jD^j/j!$,
\[
 f_\pi\in\C[t],\qquad f_\pi(t)\ne0\ (t\in\C),\quad f_\pi(0)=1.
\]
The fundamental theorem of algebra gives $f_\pi=1$. Hence $c_t=1_C$ by semisimplicity. In particular,
\[
 L(t)(x^2)=(L(t)x)^2.
\]
Comparing the coefficients of $t$ in
\[
 x^2+tD(x^2)+O(t^2)=(x+tD(x)+O(t^2))^2
\]
gives
\[
 D(x^2)=D(x)x+xD(x).
\]
By Bre\v sar's theorem \cite{bresar}, a Jordan derivation on a $2$-torsion-free semiprime ring is a derivation. Apply it to $C$.
\end{proof}

In particular, for $D$ in the complex-linear case of Theorem~\ref{gen}, the derivation identity gives
\[
 [\ad_n,[\ad_n,D]]=-[\ad_n,\ad_{D(n)}]=-\ad_{[n,D(n)]}\qquad(n\in C).
\]

\begin{lemma}\label{antilinear}
Let $S:C\to C$ be conjugate-linear, bounded in the dense case. If $q+sS(q)\in\hull(C)$ for all $q\in\cone(C)$ and all $s\in\C$, then $S=0$.
\end{lemma}
\begin{proof}
Fix $q\in\cone(C)$. For $g(z)=\prod(1+zp_j)$, $p_j\in\testcone(C)$, write $g(z)qg(z)^{-1}=\sum z^ja_j$, $a_0=q$. Fix $s\in\C$. The polynomial
\[
 H(z,w)=\sum z^ja_j+s\sum w^j S(a_j)
\]
belongs to $\hull(C)$ when $w=\bar z$. Put $K(u,v)=H(u+iv,u-iv)$. Then $K(u,v)\in\hull(C)$ for $u,v\in\R$. Apply Lemma~\ref{continue} twice:
\[
 \begin{aligned}
 K(u,v)&\in\hull(C) &&(u\in\C,\ v\in\R),\\
 K(u,v)&\in\hull(C) &&(u,v\in\C).
 \end{aligned}
\]
The change $(u,v)\mapsto(u+iv,u-iv)$ is invertible over $\C$. In particular,
\[
 H(1,0)=g(1)qg(1)^{-1}+sS(q)\in\hull(C).
\]
Also, for $z\ne0$, $zq+S(q)=z(q+z^{-1}S(q))\in\hull(C)$. Vesentini at $z=0$ gives $S(q)\in\Q(C)$.

Fix $\pi\in\mathcal P$ and put $Q=\pi(q)$, $F=\pi(S(q))$.

If $Q,F$ are both nonzero, choose $y,x$ with $y,Qy$ independent and $x,x-Fx$ independent. Such vectors exist since $Q,F$ are nonscalar quasinilpotents. Choose $g=g(1)$ carrying the first pair to the second under $\pi$. Then
\[
 \pi(H(1,0))x=(\pi(g)Q\pi(g)^{-1}+F)x=x\qquad(s=1),
\]
contrary to quasinilpotence. Thus $\pi(q)\ne0$ implies $\pi(S(q))=0$ for every $q\in\cone(C)$.

Suppose $F\ne0$ and put $q_s=q+sS(q)$. Then $q_s\in\hull(C)$ and $\pi(q_s)=Q+sF\ne0$ except for at most one $s$. Also $q_s\in\cone(C)$ for all but finitely many $s$: only the exact-index condition requires checking, and $q_s^{n_0-1}$ is a polynomial nonzero at $s=0$. Hence
\[
 0=\pi(S(q_s))=F+\bar s\,\pi(S^2(q))
\]
for two distinct values of $s$, which gives $F=0$. The spanning hypothesis and separation yield $S=0$.
\end{proof}

\begin{proof}[Completion of the proof of Theorem~\ref{gen}]
For $1\le j<r$, write
\[
 D^j=A_j+B_j,\quad A_j(x)=\tfrac12(D^j(x)-iD^j(ix)),\quad
 B_j(x)=\tfrac12(D^j(x)+iD^j(ix)).
\]
Then $A_j$ is complex-linear and $B_j$ conjugate-linear. For $q\in\cone(C)$ the polynomial
\[
 q+\sum_{j=1}^{r-1}\frac{t^j}{j!}\bigl(A_j(q)+z B_j(q)\bigr)
\]
belongs to $\hull(C)$ for $t\in\R$ and $z=e^{-2i\theta}$, $\theta\in\R$: it equals $e^{-i\theta}e^{tD}(e^{i\theta}q)$. By Lemma~\ref{continue}, first in $z$ and then in $t$, this holds for all $t,z\in\C$.
Fix $s\in\C$ and put $z=s/t$ for $t\ne0$. We obtain
\[
 q+\sum_{j=1}^{r-1}\frac{1}{j!}\bigl(t^jA_j(q)+st^{j-1}B_j(q)\bigr)\in\hull(C).
\]
The left side is polynomial in $t$. At $t=0$, Lemma~\ref{continue} gives $q+sB_1(q)\in\hull(C)$. Lemma~\ref{antilinear} gives $B_1=0$, so $D=A_1$ is complex-linear.

For $q\in\cone(C)$, Lemma~\ref{continue} gives
\[
 e^{tD}q\in\cone(C)\ (t\in\R)\quad\Longrightarrow\quad e^{tD}q\in\hull(C)\ (t\in\C).
\]
\proofstep{Case 1: $\cone\in\{\Nn,\Nil,\Q\}$.} Here $\hull(C)=\cone(C)$, so the preceding inclusion already holds for every element of $\hull(C)$.

\proofstep{Case 2: $\cone=\En$.} Fix $P\in\mathfrak I$ and $t\in\C$. Then
\[
 (P\circ e^{tD})(q)=0\quad(q\in\En(C)).
\]
The composition is a complex polynomial, continuous in the dense case since $D$ is bounded. Hence $P\circ e^{tD}\in\mathfrak I$. Consequently
\[
 x\in\hull(C)\quad\Longrightarrow\quad P(e^{tD}x)=0
 \quad\Longrightarrow\quad e^{tD}x\in\hull(C).
\]
Thus for all four choices of $\cone$,
\[
 e^{tD}\hull(C)\subseteq\hull(C)\quad(t\in\C).
\]
Apply this to $-t$ and compose with $e^{tD}$ to get equality. The complex-linear case completes the proof.
\end{proof}

\section{Optimality and open questions}\label{finalsec}
\begin{proposition}\label{necessary}
Let $A$ be semisimple with $\dim_\C A>1$. \begin{enumerate}
\item If every unital complex-linear bijection preserving $\cone(A)$ in both directions is Jordan, then
\[
 A=\spn\cone(A).
\]
\item If every continuous unital complex-linear bijection preserving $\cone(A)$ in both directions is Jordan, then
\[
 A=\overline{\spn\cone(A)}.
\]
\end{enumerate}
\end{proposition}
\begin{proof}
Otherwise choose a nonzero complex-linear functional $f$ vanishing on the indicated span, continuous in the second case by Hahn--Banach. Put
\[
 d_t=1+tf(1),\qquad U_t(a)=d_ta-tf(a)1\quad(d_t\ne0).
\]
Direct computation gives
\[
 U_t(1)=1,\quad f(U_t(a))=f(a),\quad U_t^{-1}(b)=d_t^{-1}(b+tf(b)1).
\]
For $q\in\cone(A)$, $f(q)=0$, so $U_t(q)=d_t q$. Consequently
\[
 U_t(\cone(A))=\cone(A).
\]

By hypothesis, $U_t$ is Jordan. For $\lambda\in\sigma(a)$,
\[
 \lambda+t(f(1)\lambda-f(a))\in\sigma(a).
\]
Since $\sigma(a)$ is bounded and $t$ ranges over $\C$ except possibly one point,
\[
 f(1)\lambda=f(a)\qquad(a\in A,\ \lambda\in\sigma(a)).
\]
If $f(1)=0$, then $f=0$, a contradiction. Thus $f(1)\ne0$, and
\[
 \sigma(a)=\{f(a)/f(1)\},\qquad\Q(A)=\ker f.
\]
By Zem\'anek's identity,
\[
 \rad(A)=\{a:a+\ker f\subseteq\ker f\}=\ker f.
\]
Since $A$ is semisimple, $\ker f=\{0\}$, contrary to $\dim_\C A>1$.
\end{proof}

For $\cone\in\{\Nn,\En,\Nil\}$ and semisimple $A$ with $\dim_\C A>1$, Theorem~\ref{main} and Proposition~\ref{necessary} give
\[
 \begin{aligned}
 &\text{Every unital surjective $\R$-linear }T:A\to A\\
 &\text{with }T^{-1}(\cone(A))=\cone(A)\text{ is Jordan}\quad\Longleftrightarrow\quad A=\spn\cone(A).
 \end{aligned}
\]
For continuous preservers the corresponding condition is $A=\overline{\spn\cone(A)}$. Continuous additive maps are $\R$-linear by rational homogeneity and continuity.

For unrestricted nilpotence with semiprime range and quasinilpotence with semisimple range, the kernels are determined by Propositions~\ref{nilkernel} and~\ref{inject}, respectively. The quotient map in the introduction shows that injectivity may fail under both spanning hypotheses. For fixed indices $n_0\ge3$, Proposition~\ref{fixedkernel} gives only an inclusion; whether the kernel must vanish remains open.

\begin{question}\label{openfixed}
Let $A,B$ be unital complex Banach algebras, with $B$ semisimple, and let $n_0\ge3$. Let $\cone\in\{\Nn,\En\}$ and assume that $A=\spn\cone(A)$ or $B=\spn\cone(B)$. Suppose that $T:A\to B$ is a surjective $\R$-linear map satisfying
\[
 a\in\cone(A)\iff T(a)\in\cone(B)\qquad(a\in A).
\]
Is $T$ necessarily injective? If so, Proposition~\ref{onebijective} gives a weighted Jordan isomorphism and semisimplicity of $A$.
\end{question}

We conclude with the following question, in which the nilpotent-spanning hypothesis of Theorem~\ref{main} is replaced by the assumption that the quasinilpotents span the algebra.
\begin{question}\label{openquestion}
Let $A,B$ be unital semisimple complex Banach algebras. Suppose $A=\spn\Q(A)$ and $T:A\to B$ is a unital surjective complex-linear map with
\[
 a\in\Q(A)\iff T(a)\in\Q(B)\qquad(a\in A).
\]
Is $T$ necessarily a Jordan isomorphism? Does the same hold if $T$ is continuous and $A=\overline{\spn\Q(A)}$?
\end{question}

\section*{Declaration of generative AI use}
ChatGPT (OpenAI) was used to assist with language editing, mathematical argument development and review. The authors are responsible for the final content of the manuscript.

\enlargethispage{2\baselineskip}

\end{document}